\pdfoutput=1
\documentclass[preprint,12pt]{elsarticle}

\usepackage{amsmath,amssymb,amsthm,mathtools,bm}
\usepackage{booktabs,tabularx,array,multirow}
\usepackage{placeins}
\usepackage{pdflscape}
\usepackage{graphicx}
\usepackage{tikz}
\usetikzlibrary{arrows.meta,decorations.pathreplacing}
\usepackage{microtype}
\usepackage{xcolor}
\usepackage{enumitem}
\usepackage{algorithm}
\usepackage{algpseudocode}
\makeatletter %
\renewcommand\floatc@ruled[2]{{\color{black}{\@fs@cfont #1} #2}\par}
\makeatother
\usepackage[hidelinks]{hyperref}
\usepackage[capitalize,noabbrev]{cleveref}
\usepackage[normalem]{ulem}


\journal{Reliability Engineering \& System Safety}
\biboptions{numbers,sort&compress}

\newcommand{\E}{\mathbb{E}}
\newcommand{\Prob}{\mathbb{P}}
\newcommand{\R}{\mathbb{R}}

\newcommand{\AV}{\mathrm{AV}}
\newcommand{\HV}{\mathrm{HV}}
\newcommand{\tot}{\mathrm{tot}}
\newcommand{\ramp}{\mathrm{r}}

\newcommand{\smax}{\operatorname{smax}}

\newcommand{\LDTJ}{\mbox{[LDT-Joint]}}
\newcommand{\LDTI}{\mbox{[LDT-MI]}}

\theoremstyle{definition}
\newtheorem{theorem}{Theorem}
\newtheorem{corollary}{Corollary}
\newtheorem{lemma}{Lemma}

\newcolumntype{Y}{>{\raggedright\arraybackslash}X}
\newcolumntype{L}[1]{>{\raggedright\arraybackslash}p{#1}}
\newcolumntype{C}[1]{>{\centering\arraybackslash}p{#1}}
\graphicspath{{figures/}}

\setlist[itemize]{leftmargin=1.6em,itemsep=0.25em,topsep=0.35em}

\begin{document}

\begin{frontmatter}

\title{Rare Chance-Constrained Freeway Traffic Control via Large Deviation Approximations
}

\author[columbia]{{\corref{cor1}}{Rui Xu}}
\ead{rx2291@columbia.edu}
\author[penn]{Shanyin Tong}
\ead{tong3@sas.upenn.edu}
\author[columbia,dsi]{Xuan Di}
\ead{sharon.di@columbia.edu}

\cortext[cor1]{Corresponding author.}

\affiliation[columbia]{organization={Department of Civil Engineering and Engineering Mechanics, Columbia University},
  city={New York},
  postcode={10027},
  state={NY},
  country={USA}}
\affiliation[penn]{organization={Department of Mathematics, University of Pennsylvania},
  city={Philadelphia},
  postcode={19104},
  state={PA},
  country={USA}}
\affiliation[dsi]{organization={Data Science Institute, Columbia University},
  city={New York},
  postcode={10027},
  state={NY},
  country={USA}}

\begin{abstract}
We develop a rare chance-constrained optimal control framework for freeway traffic modeled by a second-order partial differential equation coupled with a ramp queue.
The framework maximizes traffic efficiency under uncertain mainline inflow and ramp demand, while joint or individual chance constraints limit the probabilities of excessive mainline density, ramp queue spillover, and large speed differences.
To enforce them without sampling, we approximate these probabilities by large deviation theory with first- and second-order reliability methods (FORM and SORM). These approximations convert the chance-constrained problem into a tractable deterministic nonlinear optimization problem, whose size is independent of the risk threshold.
We establish sufficient conditions under which its solution is feasible for the original problem.
Experiments cover ramp metering in human-driven traffic and its combination with autonomous vehicle velocity control in mixed traffic.
In human-driven traffic, our method satisfies the chance constraint for risk thresholds of 0.5\% and 5\% on every seed without weight tuning, unlike conditional value-at-risk (CVaR) and scenario-based min--max control.
In mixed traffic, it has higher throughput and smaller ramp delay than CVaR and feedback ramp metering.
\end{abstract}


\end{frontmatter}

\section{Introduction}
\label{sec:introduction}

Uncertainties in freeway systems
may arise from various sources, such as on ramp demands and upstream inflows. 
Traffic management strategies without accounting for uncertainties can severely degrade system efficiency and safety,
resulting in on ramp queuing, traffic congestion, and large speed differences between upstream and downstream traffic.
These adverse events directly lead to
capacity breakdown and crash risk
\cite{lee2002crash,haule2021safety}.
Despite these significant impacts, commonly used risk-neutral control
methods, including feedback ramp metering \cite{papageorgiou1991alinea},
optimal control with predicted demands \cite{papamichail2010coordinated},
and learning-based control
\cite{wei2019rlsurvey,belletti2018rampmetering,chu2019cacc}, focus on nominal or average
traffic behavior under uncertainty without explicitly accounting for these
risks.
This motivates us to develop risk-aware
traffic control methods accounting for the tail behavior (extreme outcomes)
under uncertainty.

Risk-aware control methods that account for traffic risk can be divided
into two bodies of literature: objective-based approaches that penalize risk
through the objective function, and constraint-based approaches that explicitly
impose risk as additional constraints. Objective-based methods are implemented
either by evaluating the objective under the worst-case scenario
\cite{chow2014robust_ramp,liu2014robustmpc}, or by directly penalizing tail
behavior in the objective, as in conditional value-at-risk (CVaR) control,
which penalizes the average cost over the worst fraction of uncertainty
realizations \cite{papatzikou2017cvar,shi2024perimeter}. Unlike objective-based
methods, which account for risk indirectly through penalties, constraint-based
methods impose explicit safety requirements and provide direct control over
undesirable events
\cite{zhao2020drcc_cacc,pooladsanj2023ramp}. These constraints can be imposed
deterministically with control barrier functions (CBFs) that maintain the
system within a safe set for each prescribed disturbance realization
\cite{alan2023cbf_av}. Alternatively, they can be imposed probabilistically by
requiring the probability of an extreme traffic event to stay below a
prescribed risk threshold, leading to standard chance constraints (CCs) under
a given uncertainty distribution \cite{wu2010chance_ramp,lyu2021merging}, and
distributionally robust chance constraints (DRCCs) over a family of plausible distributions
\cite{zhao2020drcc_cacc,gu2022dr_ramp}. Because chance constraints neither rely
on a predefined set of realizations nor require adding a large number of
realization-specific constraints, they are well suited to traffic problems and
are the focus of this work.

Despite these advantages, CCs and DRCCs remain computationally
challenging.
Sampling-based reformulations of CCs require increasingly many samples as the
risk threshold decreases, and each sample requires a solution of the
traffic model \cite{calafiore2006scenario,mehr2017stl,tong2022rare}. DRCCs are
generally difficult to solve, and existing tractable reformulations rely on
special assumptions, such as convexity or affine dependence on the uncertainty
\cite{gu2022dr_ramp}.
Such assumptions are rather limited for real-world traffic risk modeling.  

Motivated by the above gaps, we propose a stochastic optimal control problem that maximizes traffic efficiency, subject to chance constraints on
multiple rare events. The traffic dynamics follow a second-order
partial differential equation (PDE) model coupled with the ramp queue. The controls are the ramp metering rate and, in mixed traffic, the
velocity field of autonomous vehicles (AVs).
We address the computational challenge using large deviation theory (LDT), a
method that approximates rare event probabilities through the LDT optimizer, the most likely realization of the uncertain
event. The probability is then estimated by the first-order (FORM) or second-order (SORM) reliability method, which approximate the event boundary
at the LDT optimizer by a hyperplane or a quadratic surface 
\cite{tong2021extreme,breitung1984sorm}.
Embedding these approximations in the
control problem turns the chance-constrained optimization problem into a deterministic
single-level nonlinear optimization problem. The size of this optimization problem is
independent of the risk threshold.
Sufficient conditions are further established under which its solution is feasible for the original chance constraint.

The contributions of this paper include: (1) a chance-constrained
formulation for controlling multiple congestion and safety risks under
uncertain traffic dynamics; (2) an LDT-based reformulation of the chance
constraints, resulting in a tractable single-level nonlinear optimization problem; and (3) numerical validation in two traffic control settings,
ramp metering in human-driven traffic and joint ramp metering and AV velocity
control in mixed traffic.

The remainder of the paper is organized as follows. \Cref{sec:related_work} reviews
risk-aware traffic control literature. \Cref{sec:preliminaries}
introduces the LDT, chance constraints, and the traffic flow model of human-driven vehicles. \Cref{sec:problem_formulation} formulates the risk control problems in the freeway setting; \Cref{sec:methodology} develops the LDT-based solution methodology and establishes feasibility guarantees for its solutions. \Cref{sec:numerical_experiments} presents the numerical
experiments to validate the proposed method in the two traffic control settings. \Cref{sec:conclusion} concludes the paper and presents the future research directions.

\section{Related work}
\label{sec:related_work}

We will focus on two application areas of risk-aware freeway traffic control, namely, ramp metering control and speed control for autonomous vehicles (AV).
Ramp metering regulates the inflow into the freeway mainline from on ramps \cite{papageorgiou2002overview,siri2021survey}.
ALINEA is a deterministic feedback law that adjusts the metering rate
of an on ramp based on the measured occupancy downstream of the ramp
\cite{papageorgiou1991alinea}, and HERO coordinates this feedback over several
on ramps \cite{papamichail2010hero}.
Optimal control \cite{gomes2006actm} and model predictive control (MPC)
\cite{papamichail2010coordinated} optimize metering rates over macroscopic
traffic models \cite{daganzo1994ctm,kotsialos2002metanet} with known and
deterministic demand.
None of the aforementioned studies accounts for random traffic demands from on ramps.

Uncertainty-aware methods for ramp metering are developed accordingly in terms of
the source of randomness, such as the on ramp demand, the upstream
mainline traffic, and the freeway capacity, and of how this randomness is
treated in the control design.
Among objective-based methods, robust and scenario-based MPC
minimizes the worst-case total time spent over a prescribed uncertainty
set or scenario library \cite{chow2014robust_ramp,liu2014robustmpc}.
Constraint-based methods instead bound a traffic quantity, such as the
gap at the merge, the demand relative to the freeway capacity, or the ramp queue. Deterministically, a gap
criterion at the moment of release keeps the merge safe under random arrivals
\cite{pooladsanj2023ramp,pooladsanj2023network}. Probabilistically, chance-constrained control
bounds the probability that the demand exceeds the freeway capacity
\cite{wu2010chance_ramp}.
Stochastic signal temporal logic (STL) specifications bound the
probability that the ramp queue stays above a threshold over a time window,
and they are enforced through sample-based synthesis
\cite{mehr2017stl}.
Distributionally robust chance constraints on the ramp queue are
approximated through the worst-case conditional value-at-risk (WCVaR) and
semidefinite programming (SDP) \cite{gu2022dr_ramp}.
Two limitations remain.
First, the majority of these studies consider only one risk measure, such as
the on ramp demand exceeding the freeway capacity \cite{wu2010chance_ramp}
or the ramp queue exceeding a threshold
\cite{liu2014robustmpc,mehr2017stl,gu2022dr_ramp}.
Many times, however, we need to mitigate these traffic risks altogether.
Second, the probability is either computed analytically,
which is oversimplified with affine assumptions
\cite{wu2010chance_ramp,gu2022dr_ramp},
or estimated with sampling,
where sample sizes grow as the rare event becomes less probable, and each sample requires the evaluation of a traffic model
\cite{mehr2017stl}.

Risk-aware speed control for AVs aims to regulate individual cars' speed
choice \cite{guanetti2018control,di2021survey} under uncertainties, such as the motion of the surrounding vehicles.
Among objective-based methods, robust data-driven predictive control
minimizes the car-following cost under the worst-case motion of the preceding
vehicles \cite{shang2024robust}, and risk-averse MPC minimizes it under the
worst-case distribution of their driving modes \cite{schuurmans2020riskaverse}.
Constraint-based methods instead bound the spacing to the surrounding vehicles.
Deterministically, CBFs keep a safe distance to the preceding vehicle under
bounded disturbances \cite{alan2023cbf_av,molnar2022issf}. Probabilistically, CBFs enforce
collision avoidance in merging under Gaussian motion of the surrounding
vehicles \cite{lyu2021merging}, and stochastic MPC bounds the
collision probability in highway driving \cite{brudigam2023smpc}.
Distributionally robust MPC imposes probabilistic spacing requirements
\cite{zhao2020drcc_cacc,schuurmans2023safe}.
These methods scale poorly to
dense freeway traffic.
Continuum models governed by partial differential equations (PDEs)
avoid this scalability challenge by
representing many AVs through an aggregate state and a velocity
field \cite{huang2020mfg,huang2020mixed}.
They provide the
basis for scalable vehicle speed control, but PDE traffic flow models
accounting for uncertainties are understudied.

In both areas, a tractable method is still needed that optimizes
traffic efficiency while controlling the probability of multiple traffic risks
under uncertain mainline inflow and on ramp demand.
\Cref{tab:risk_compare} summarizes how the existing studies address risks in freeway control settings. %

\clearpage
\begin{landscape}
\begin{table}[p]
\centering
\setlength{\abovecaptionskip}{0pt}
\setlength{\belowcaptionskip}{1pt}
\caption{Freeway control studies under uncertainty and their treatment of
risk.
}
\label{tab:risk_compare}
\begingroup
\fontsize{7.4}{8.4}\selectfont
\setlength{\tabcolsep}{2.5pt}
\renewcommand{\arraystretch}{0.9}
\begin{tabularx}{\linewidth}{@{}L{0.09\linewidth}L{0.13\linewidth}L{0.10\linewidth}L{0.14\linewidth}L{0.10\linewidth}L{0.12\linewidth}L{0.10\linewidth}Y@{}}
\toprule
\textbf{Reference} &
\textbf{Traffic model} &
\textbf{Source of uncertainty} &
\textbf{Risk measure} &
\textbf{Risk model} &
\textbf{Control objective} &
\textbf{Control variable} &
\textbf{Methodology} \\
\midrule
\addlinespace[2pt]
\multicolumn{8}{@{}l}{\textbf{Ramp metering: deterministic and uncertainty-aware designs}}\\
\addlinespace[2pt]
Papageorgiou et al.~\cite{papageorgiou1991alinea}
& Linearized first-order model
& None
& Mainline occupancy $>$ set point
& None
& None (feedback rule)
& Ramp metering rate
& Feedback on measured occupancy \\
\addlinespace[1pt]
Gomes and Horowitz~\cite{gomes2006actm}
& ACTM
& None
& Ramp queue $>$ threshold
& Hard constraint
& Min. total time spent
& Ramp metering rate
& Finite-horizon optimal control \\
\addlinespace[1pt]
Liu et al.~\cite{liu2014robustmpc}
& METANET
& Demand
& Ramp queue $>$ threshold
& Robust (worst scenario)
& Min. worst-case total time spent
& Metering rate and speed limits
& Scenario-based min--max MPC \\
\addlinespace[1pt]
Wu et al.~\cite{wu2010chance_ramp}
& Zone flow balance
& Stochastic capacity
& Demand $>$ capacity
& CC
& None (feedback rule) 
& Ramp metering rate
& Deterministic equivalent via the capacity quantile \\
\addlinespace[1pt]
Mehr et al.~\cite{mehr2017stl}
& ACTM
& Random arrivals
& Queue $>$ threshold over a time window
& CC (STL specification)
& Min. expected total travel time
& Ramp metering rate
& Sampling of the chance constraint \\
\addlinespace[1pt]
Gu et al.~\cite{gu2022dr_ramp}
& CTM
& Demand
& Ramp queue $>$ threshold
& DRCC
& Min. total travel delay
& Ramp metering rate
& WCVaR approximation solved as an SDP \\
\addlinespace[1pt]
Belletti et al.~\cite{belletti2018rampmetering}
& LWR, Godunov scheme %
& Random inflow
& None
& None
& Max. expected total outflow
& Ramp metering rate
& Multi-task deep reinforcement learning \\
\addlinespace[1pt]
Pooladsanj et al.~\cite{pooladsanj2023ramp}
& Vehicle following
& Random vehicle arrivals
& Merge gap $<$ safety threshold
& Hard constraint
& Max. throughput
& Ramp release policy
& Reactive release policy \\
\addlinespace[1pt]
\addlinespace[3pt]
\midrule
\addlinespace[2pt]
\multicolumn{8}{@{}l}{\textbf{AV and mixed-traffic control: deterministic and uncertainty-aware designs}}\\
\addlinespace[2pt]
Zhao and Zhang~\cite{zhao2020drcc_cacc}
& Vehicle dynamics
& Preceding cars' motion
& Spacing $<$ safety threshold
& DRCC
& Min. tracking and control cost
& AV acceleration
& SDP reformulation within MPC \\
\addlinespace[1pt]
Lyu et al.~\cite{lyu2021merging}
& Vehicle dynamics
& Surrounding cars' motion
& Collision
& CC (control barrier function)
& Min. deviation from a nominal controller
& AV acceleration
& Deterministic equivalent, quadratic program \\
\addlinespace[1pt]
Alan et al.~\cite{alan2023cbf_av}
& Vehicle dynamics
& Actuation disturbance
& Following distance $<$ safety threshold
& Hard constraint
& Min. deviation from a nominal controller
& AV acceleration
& Input-to-state safe control barrier function \\
\addlinespace[1pt]
Shang et al.~\cite{shang2024robust}
& Input--output data of mixed traffic
& Preceding cars' motion
& Spacing $<$ safety threshold
& Robust (worst case)
& Min. worst-case tracking cost
& AV acceleration
& Robust data-driven predictive control \\
\addlinespace[1pt]
Huang et al.~\cite{huang2020mfg,huang2020mixed}
& ARZ and mean-field game
& None
& Unstable traffic
& None
& Min. each AV's driving cost
& AV velocity field
& Mean-field game \\
\addlinespace[1pt]
\addlinespace[3pt]
\midrule
\addlinespace[2pt]
\textbf{This paper}
& \textbf{Coupled PDE--ODE (ARZ + ramp queue)}
& \textbf{Mainline inflow and ramp demand}
& \textbf{Density, queue, or speed difference $>$ threshold}
& \textbf{CC, joint or individual}
& \textbf{Max. expected TTD, penalty on rejected ramp demand}
& \textbf{Metering rate and AV velocity field}
& \textbf{LDT reformulation} \\
\bottomrule
\end{tabularx}
\par\vspace{2pt}
{\raggedright\noindent Abbreviations: ACTM, asymmetric cell transmission model; ARZ, Aw--Rascle--Zhang; CTM, cell transmission model; LWR, Lighthill--Whitham--Richards; ODE, ordinary differential equation; TTD, total travel distance.\par}

\endgroup
\end{table}
\end{landscape}
\clearpage

\section{Preliminaries}\label{sec:preliminaries}

This section reviews the approximations of rare-event probabilities through large deviation theory and their use in chance-constrained optimization.
It then introduces the Aw--Rascle--Zhang (ARZ) traffic flow model for human-driven vehicles.

\subsection{Large deviation theory}
\label{subsec:ldt}

\subsubsection{Large deviation theory and approximations for rare event probability}
\label{subsec:ldt_prelim}

The estimation of rare event probability can be formulated as the following mathematical problem. Suppose the uncertain parameter of the system $\theta\in\R^{n_\theta}$ follows a standard Gaussian distribution, i.e., $\theta\sim\mathcal N(0,I_{n_\theta})$.
The parameter-to-event map $F(U,\theta)$ models the whole mechanism of the system and maps the random parameter $\theta$ to a scalar observation,  for any fixed $U$ representing extra problem parameters.
Given
a prescribed threshold $z$, the rare event set includes the parameter leading to an extreme observation, i.e.,
$\{F(U,\theta)\geq z\}$, and we want to estimate the rare event probability, i.e., its probability measure $\Prob\big(F(U,\theta)\geq z\big)$. 
Sampling-based estimation suffers from exponential growth of the computational costs as the
event becomes rarer, thus we consider a large deviation theory (LDT) framework \cite{tong2021extreme,tong2022rare}, which connects the probability with an optimization problem to identify the most important (the most likely) realization of the event (under certain regularity assumptions of $F$),

\begin{equation}
\label{eq:ldt}
  \Prob\big(F(U,\theta)\geq z\big)
  \;\asymp\;
 \,\exp\!\Big(-\tfrac12\|\theta^\star (U,z) \|^{2}\Big), \text{ as } z \to\infty,
\end{equation}
where $\asymp$ denotes the log-asymptotics\footnote{$\asymp$ means the ratio between the logarithms of LHS and RHS goes to one as $z \to\infty$.} and $\theta^\star$ is the LDT optimizer, also called the most probable point
(MPP) or instanton, obtained by solving the following optimization problem
\begin{equation}
\label{eq:mpp}
    \theta^\star(U,z):=\underset{\theta\in\R^{n_\theta}}{\arg\,\min}\;
    \left\{\tfrac{1}{2}\|\theta\|^{2}:
    F(U,\theta)\geq z\right\}.
\end{equation}

LDT represents the rare event probability through the LDT optimizer, which captures the log-decay rate of its probability. The LDT optimizer can then be used to build further approximations of rare event probability by combining geometric information. These LDT approximations \cite{tong2021extreme,tong2022rare} are also called first- and second-order reliability methods (FORM/SORM) in engineering
\cite{hasofer1974exact,rackwitz1978structural,breitung1984sorm,rackwitz2001reliability}.
They approximate the Gaussian measure of the set bounded by the first- or the second-order Taylor expansion of $F$ at the LDT optimizer $\theta^\star$, asymptotically for large $\|\theta^\star\|$ \cite{breitung1984sorm,tong2021extreme}, which leads to closed-form approximations to rare event probability,

\begin{equation}\label{eq:form_sorm_approx}
  \Prob\big(F(U,\theta)\geq z\big)
  \;\approx\;
  \widehat P_k(U,\theta^\star),
  \qquad k\in\{1,2\},
\end{equation}
with the first-order estimate $\widehat P_1$ (FORM) based on the tangent half-space at the LDT optimizer, and the second-order estimate $\widehat P_2$ (SORM) based on the paraboloid approximating the rare event boundary,
\begin{subequations}\label{eq:form_sorm_prob}
\begin{align}
  \widehat P_1(U,\theta^\star)
  &:= \Phi\big(-\|\theta^\star\|\big),
  \label{eq:form_sorm_prob_form}\\
  \widehat P_2(U,\theta^\star)
  &:= \big(2\pi\|\theta^\star\|^2\big)^{-1/2}
  \exp\!\big(-\tfrac12\|\theta^\star\|^2\big)
  \big[\det\big(I_{n_\theta}-\nu H_{\mathrm{LDT}}\big)\big]^{-1/2},
  \label{eq:form_sorm_prob_sorm}
\end{align}
\end{subequations}
where $\Phi(\cdot)$ is the cumulative distribution function (CDF) of
a standard normal distribution. The prefactor of
\eqref{eq:form_sorm_prob_sorm} is the leading-order asymptotic of
$\Phi(-\|\theta^\star\|)$ as $\|\theta^\star\|\to\infty$, and an upper
bound of it \cite{tong2021extreme}. The matrix $H_{\mathrm{LDT}}$ is the
Hessian of $F$ at the LDT optimizer projected onto the tangent plane of the rare
event boundary,
\begin{equation}\label{eq:sorm_H}
  H_{\mathrm{LDT}}
  =\big(I_{n_\theta}-\hat n\hat n^{\top}\big)\,
    \nabla_\theta^2F(U,\theta^\star)\,
    \big(I_{n_\theta}-\hat n\hat n^{\top}\big),
  \qquad
  \hat n=\frac{\nabla_\theta F(U,\theta^\star)}
              {\big\|\nabla_\theta F(U,\theta^\star)\big\|}.
\end{equation}
The scalar $\nu\geq0$ is the Lagrange multiplier of the constraint
in \eqref{eq:mpp}, and the first-order optimality condition
$\theta^\star=\nu\nabla_\theta F(U,\theta^\star)$ holds at the LDT optimizer, so
that $\nu=\|\theta^\star\|/\|\nabla_\theta F(U,\theta^\star)\|$.
The determinant in \eqref{eq:form_sorm_prob_sorm} equals
$\prod_{i=1}^{n_\theta-1}\big(1-\nu\kappa_i\big)$, where $\kappa_i$,
$i=1,\dots,n_\theta-1$, are the eigenvalues of $H_{\mathrm{LDT}}$, or
equivalently, the eigenvalues of $\nabla^2_\theta F(U,\theta^\star)$
projected on the tangent plane, one for the curvature in each tangent direction. The
product carries the geometric information of the rare event boundary at
the LDT optimizer \cite{tong2023large}.

If the rare event set is nonconvex or has several
branches, the solution to the LDT optimization \eqref{eq:mpp} might not be unique, thus requiring obtaining
multiple minimizers of \eqref{eq:mpp} and estimating the
probability from an accumulation of their local contributions
\cite{derkiureghian1998multimpp}.

\subsubsection{Chance-constrained optimization and reformulations through LDT}
\label{subsec:cc_prelim}

We now consider an optimization problem with decision variable $U$, which influences both the objective $J(U)$ and the occurrence of the rare event through $F(U,\theta)$ discussed in \cref{subsec:ldt_prelim}. To minimize the objective while keeping the probability of the extreme event under a given risk threshold $0<\alpha\ll 1$, we formulate the problem as a chance-constrained optimization problem as below:

\begin{equation}\label{eq:cc_problem}
\begin{alignedat}{2}
    &{\min_{U}}\quad && J(U) \\
    &\text{s.t.}\quad
    && \Prob\big(F(U,\theta)\ge z\big)\le \alpha.
\end{alignedat}
\end{equation}
Sampling-based methods
\cite{calafiore2006scenario,luedtke2008sample,pagnoncelli2009saa}
for solving \eqref{eq:cc_problem} become intractable for small $\alpha$, as the number of variables and constraints scales as $O(1/\alpha)$, resulting in an extremely large-scale nonlinear constrained optimization problem.
Thus, it is natural to consider LDT approximations discussed in \cref{subsec:ldt_prelim}, 
by substituting the probability in
\eqref{eq:cc_problem} with the LDT approximations $\widehat P_k$ in
\eqref{eq:form_sorm_prob}, which results in a sampling-free bilevel optimization problem:
\begin{equation}\label{eq:bilevel}
\begin{alignedat}{2}
    &{\min_{U}}\quad && J(U) \\
    &\text{s.t.}\quad
    && \widehat P_k\big(U,\theta^\star(U,z)\big)\le\alpha,\\
    &&& \theta^\star(U,z)=\underset{\theta\in\R^{n_\theta}}{\arg\,\min}\;
    \left\{\tfrac{1}{2}\|\theta\|^{2}:
    F(U,\theta)\geq z\right\}.
\end{alignedat}
\end{equation}
Replacing the lower-level
problem \eqref{eq:mpp} by its  Karush--Kuhn--Tucker (KKT)
 conditions yields the deterministic single-level nonlinear
programming (NLP) formulation \cite{tong2022rare}, with extra variables on Lagrange multiplier $\nu \geq 0$ and LDT optimizer $\theta^\star$,
\begin{subequations}\label{eq:nlp}
\begin{alignat}{2}
    &{\min_{\mathclap{U,\,\theta^\star,\,\nu\ge 0}}}\quad
    && J(U) \label{eq:nlp_obj}\\
    &\text{s.t.}\quad
    && \widehat P_k(U,\theta^\star)\le\alpha, \label{eq:nlp_prob}\\
    &&& F(U,\theta^\star)=z, \label{eq:nlp_limit}\\
    &&& \theta^\star=\nu\,\nabla_\theta F(U,\theta^\star). \label{eq:nlp_kkt}
\end{alignat}
\end{subequations} 
Here, \eqref{eq:nlp_prob} enforces the probability constraint through
the LDT approximations, \eqref{eq:nlp_limit} enforces the LDT optimizer on the
boundary of the rare event set, and \eqref{eq:nlp_kkt} is the first-order optimality
condition of \eqref{eq:mpp}, with the multiplier $\nu\geq0$ orienting
the normal toward the rare event set---the same multiplier that
scales the SORM correction in \eqref{eq:form_sorm_prob_sorm}. 
The resulting NLP enforces
the rare chance constraint without sampling, and can be solved by
off-the-shelf gradient-based solvers (e.g., IPOPT
\cite{wachter2006implementation}), and its complexity does not scale with
the threshold $\alpha$. 
This formulation serves as the foundation of our model and methodology; the traffic-specific formulation will be introduced later in \Cref{sec:problem_formulation}.

\subsection{Traffic model: ARZ model %
}
\label{subsec:arz_prelim}

Consider a freeway stretch of length $L$ over a time horizon of length
$T$, and let $\Omega:=(0,L)\times(0,T]$ denote the corresponding
space-time domain, where $x$ denotes location along the stretch and $t$
denotes time.
For a single vehicle class, the macroscopic state consists of the vehicle traffic flow density
$\rho(x,t)$ representing the number of vehicles per unit road length (aggregated across
lanes), and its velocity field $u(x,t)$. The second-order ARZ
model \cite{aw2000arz,zhang2002arz} carries the velocity field as an independent
state through the generalized velocity $w(x,t)$:
\begin{subequations}
\label{eq:arz}
\begin{alignat}{2}
  \partial_t\rho+\partial_x(\rho u)&=0
  &\quad&\text{in }\Omega,
  \label{eq:arz_cons}\\
  \partial_t w+u\,\partial_x w&=\tfrac{1}{\tau}\big(V(\rho)-u\big)
  &\quad&\text{in }\Omega,
  \label{eq:arz_relax}\\
  w&=u+h(\rho)
  &\quad&\text{in }\Omega.
  \label{eq:arz_w}
\end{alignat}
\end{subequations}
Equation \eqref{eq:arz_cons} is the conservation of mass/continuity equation for the vehicle traffic flow. Equation
\eqref{eq:arz_relax} relaxes the velocity $u$ toward the equilibrium speed
$V(\rho):=u_{\mathrm f}(1-\rho/\rho_{\mathrm{jam}})$ over a given relaxation
time $\tau>0$, where $V$ is the Greenshields speed--density relation
\cite{greenshields1935capacity} with given free-flow speed $u_{\mathrm f}$
and jam density $\rho_{\mathrm{jam}}$. Equation \eqref{eq:arz_w} defines
$w$ through the given hesitation (pressure) function $h(\rho)=\rho^{\gamma}$ with exponent
$\gamma\geq1$. 

\section{Problem formulation}
\label{sec:problem_formulation}

This section first states the risk control problems in generic form
and specifies their control variables and objective
in \cref{subsec:problem_statement}. \Cref{subsec:traffic_model} then
specifies the traffic model and its uncertain inputs;
\cref{subsec:risk_measure} defines the three traffic risk measures; and
\cref{subsec:model_summary} summarizes all model components.

\subsection{Problem statement}
\label{subsec:problem_statement}

We study the stochastic optimal control of ramp metering and the AV velocity field on a freeway stretch, aiming to maintain mainline traffic efficiency, while imposing chance constraints to control the risks of excessive mainline density, ramp queue spillover, and large speed differences, formulated either as one joint chance constraint or as multiple individual chance constraints.

We restrict our study to a freeway stretch with one on ramp.
The system has two sources of uncertainty, the upstream mainline inflow and the on ramp demand, both represented by the random parameter $\theta$. Vehicles arrive at the ramp according to an uncertain demand and queue
until admitted by the ramp meter; the admitted flow merges into the mainline, whose
upstream inflow is also uncertain. 
The control variable is denoted by $U$ and takes values in an admissible control set $\mathcal U$, both specified in \cref{subsubsec:control_variables}.

The mathematical formulation of the risk-aware optimal control problem can be expressed in two ways, depending on how multiple risk constraints are enforced.
The first framework considers the joint probability of different risk events and requires the probability that any of these events occurs to be small. By accounting for the dependence among different risk events, this approach can be formulated as the following joint chance-constrained optimization problem:

\begin{equation}\label{eq:general_cc}
\begin{alignedat}{2}
  &{\min_{\mathclap{U\in\mathcal U}}}\quad && \E\big[J(U, \theta)\big] \\
  &\text{s.t.}\quad
  && \Prob\Big(\bigcup_{j\in\mathcal J}\big\{F_j(U,\theta)\geq z_j\big\}\Big)\leq\alpha,
\end{alignedat}
\end{equation}
where the objective $J(U, \theta)$ promotes mainline traffic efficiency, measured by expected total travel distance (TTD), while penalizing overly restrictive ramp metering (both terms are defined in \eqref{eq:objective}).
The probability in the constraint is a joint probability associated with three risks, indexed by $j\in\mathcal J:=\{\rho,Q,v\}$. These are (i) the density risk, excessive mainline density, indicating congestion and capacity breakdown; (ii) the queue risk, ramp queue spillover into the surface network; and (iii) the speed difference risk, large speed differences, which are associated with increased crash risk. These risks are characterized by the parameter-to-event maps $F_j$ (as discussed in \cref{sec:preliminaries} and later defined specifically for traffic in \cref{subsec:risk_measure}), together with prescribed thresholds $z_j$, such that $\{F_j\geq z_j\}$ defines the corresponding extreme event/risk to avoid. The joint chance constraint requires that the probability of occurrence of any of these three events remain below a given risk threshold $\alpha\ll 1$ (e.g., probability of occurrence is less than $1\%$).

The second framework uses multiple
individual chance constraints, by directly assigning the individual risk threshold $\alpha_j>0$ to constrain the probability of each event, requiring $\sum_{j\in\mathcal J}\alpha_j=\alpha$,

\begin{equation}\label{eq:general_cc_individual}
\begin{alignedat}{2}
  &{\min_{\mathclap{U\in\mathcal U}}}\quad && \E\big[J(U, \theta)\big] \\
  &\text{s.t.}\quad
  && \Prob\big(F_j(U,\theta)\geq z_j\big)\leq\alpha_j,\qquad j\in\mathcal J.
\end{alignedat}
\end{equation}
Since $\Prob(\cup_{j\in\mathcal J}\{F_j(U,\theta)\geq z_j\})\leq\sum_{j\in\mathcal J} \Prob(F_j(U,\theta)\geq z_j)$,
every feasible
point of \eqref{eq:general_cc_individual} is feasible for
\eqref{eq:general_cc}, i.e., the constraint of \eqref{eq:general_cc_individual} imposes a stronger requirement than that in \eqref{eq:general_cc}.

Both the objective function $J$ and the parameter-to-event maps $F_j$ in these frameworks depend on the solution of the traffic dynamics governed by the coupled PDE--ODE model.
This model couples the ARZ traffic flow model of \cref{subsec:arz_prelim} with an ordinary differential equation (ODE) for the time evolution of the ramp queue and is discussed in \cref{subsec:traffic_model}.
Abstractly, this dependence can be expressed as follows, taking the parameter-to-event map as an example:
\begin{equation}\label{eq:composition_map}
    F_j: (U, \theta) \xrightarrow{\text{PDE dynamics}} (\rho, u, Q) \xrightarrow{\text{risk measure}} M_j(\rho, u, Q) \in \R,
\end{equation}
where the traffic density $\rho$ and the velocity $u$ are functions of space and time, and the queue length $Q$, the number of vehicles queued at the on ramp, is a function of time. They are solved from the coupled PDE--ODE model given the random parameter $\theta$ and the control $U$. In the mixed traffic model of \cref{subsec:traffic_model}, $\rho$ is the total density $\rho_{\tot}$ and $u$ is the HV velocity $u_{\HV}$.
$M_j$ is the risk measure that maps the traffic state variables to a scalar observation. We provide detailed specifications of each component: the control variables and the objective function in \cref{subsubsec:control_variables,subsubsec:objective}, and the traffic dynamics, uncertainty, and risk measures in \cref{subsec:traffic_model,subsec:risk_measure}.

\subsubsection{Control variables}
\label{subsubsec:control_variables}
We consider two control settings:
\begin{itemize}
  \item Setting~1: the traffic is purely human-driven. The control variable is the ramp metering rate, $U=r$, where $r(t)\in[0,1]$ is the fraction of the maximum ramp flow released to the mainline.
  \item Setting~2: the traffic is mixed, with both human-driven vehicles (HVs) and AVs. The control variables are the ramp metering rate $r(t)$ and the AV velocity field $u_{\AV}(x,t)$, $U=(r,u_{\AV})$.
\end{itemize}
The two settings share the same freeway stretch, uncertain inputs, objective, and traffic risk measures.

The admissible control set $\mathcal U$ of \eqref{eq:general_cc} and
\eqref{eq:general_cc_individual} is specified per setting. In Setting~1,
$\mathcal U=\mathcal U_r:=\{r:[0,T]\to[0,1]\}$; in Setting~2,
$\mathcal U=\mathcal U_r\times\mathcal U_{\AV}$ with
$\mathcal U_{\AV}:=\{u_{\AV}:u_{\AV}^{\min}\leq u_{\AV}(x,t)\leq
u_{\AV}^{\max}\}$ for given speed bounds
$0<u_{\AV}^{\min}<u_{\AV}^{\max}$.

\subsubsection{Objective}
\label{subsubsec:objective}
The traffic states are the AV density $\rho_{\AV}(x,t)$, the HV density $\rho_{\HV}(x,t)$, the HV velocity $u_{\HV}(x,t)$, and the ramp queue length $Q(t)$, and the uncertain on ramp demand is $d(t;\theta^{\ramp})$, where $\theta^{\ramp}$ is the part of the random parameter $\theta$ that represents the demand. They are defined with the traffic model in \cref{subsec:traffic_model}.
For a given realization of random parameter $\theta$ and control variable $U$, the traffic
states $(\rho_{\AV},\rho_{\HV},u_{\HV},Q)$ 
are the solutions to the coupled PDE--ODE model
\eqref{eq:coupled_dynamics}--\eqref{eq:ramp_queue}, and the objective is the
following functional of these states,  combining
the costs associated with mainline traffic efficiency and on-ramp queuing:
\begin{equation}
\begin{aligned}
  J(U,\theta)
  ={}&
    -\int_0^T\!\!\int_0^L
    \big(\rho_{\AV}u_{\AV}+\rho_{\HV}u_{\HV}\big)(x,t)\,
    \mathrm dx\,\mathrm dt\\
    &+\zeta\int_0^T(1-r(t))\,d(t;\theta^{\ramp})\,\mathrm dt,
\end{aligned}
  \label{eq:objective}
\end{equation}
where the first term is the negative of the mainline TTD, the integral of the mainline flux over $[0,L]\times[0,T]$
\cite{wang2019integrated_ttd,lu2011novel_ttd}, and the second term penalizes
rejected ramp demand which remains on ramp with a given weight $\zeta>0$.
In Setting~1, no AVs are present, so $\rho_{\AV}\equiv0$ and the first term is the HV flux alone.
Minimizing
the expected value of objective $\E[J(U,\theta)]$ therefore promotes mainline traffic efficiency while
discouraging overly restrictive metering. 

\subsection{Traffic modeling}
\label{subsec:traffic_model}

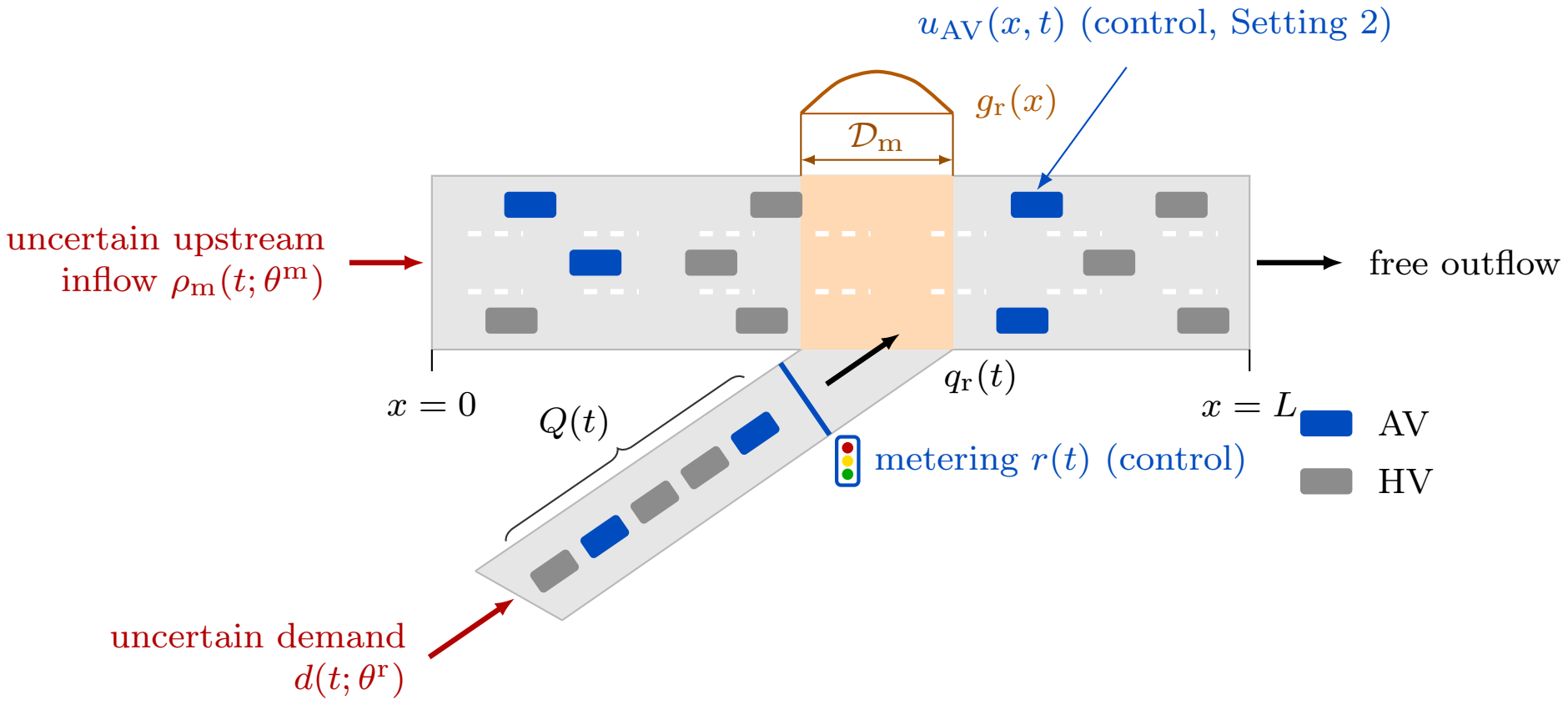
\begin{figure}[t]
\centering
\colorlet{cAV}{blue!60!cyan!75!black}
\colorlet{cHV}{black!45}
\colorlet{cMerge}{orange!30}\colorlet{cCtrl}{cAV}\colorlet{cUnc}{red!70!black}
\resizebox{0.92\textwidth}{!}{%
\begin{tikzpicture}[x=1.15cm,y=1.15cm,every node/.style={font=\scriptsize}]
  \fill[gray!20,rounded corners=1pt] (-0.05,1.55) rectangle (5.60,2.75);
  \draw[gray!55] (-0.05,1.55) rectangle (5.60,2.75);
  \fill[cMerge] (2.50,1.55) rectangle (3.55,2.75);
  \foreach \y in {1.95,2.35}
    \foreach \x in {0.20,1.00,1.80,2.60,3.40,4.20,5.00}
      \draw[white,very thick,dashed] (\x,\y)--(\x+0.38,\y);
  \draw[black] (-0.05,1.55) -- (-0.05,1.40); \node[anchor=north] at (-0.05,1.38) {$x=0$};
  \draw[black] (5.60,1.55) -- (5.60,1.40); \node[anchor=north] at (5.60,1.38) {$x=L$};
  \draw[orange!60!black] (2.50,2.75) -- (2.50,3.18);
  \draw[orange!60!black] (3.55,2.75) -- (3.55,3.18);
  \draw[{Latex[length=1.1mm]}-{Latex[length=1.1mm]},orange!60!black] (2.50,2.86) -- (3.55,2.86);
  \node[orange!60!black,anchor=south,inner sep=1.5pt] at (3.025,2.87) {$\mathcal D_{\mathrm m}$};
  \draw[orange!70!black] (2.50,3.18) -- (3.55,3.18);
  \draw[thick,orange!70!black] plot[smooth] coordinates
    {(2.50,3.18) (2.76,3.40) (3.025,3.47) (3.29,3.40) (3.55,3.18)};
  \node[orange!70!black,anchor=west] at (3.58,3.26) {$g_{\ramp}(x)$};
  \foreach \x/\y/\c in {%
    0.32/1.66/cHV,2.05/1.66/cHV,3.85/1.66/cAV,5.10/1.66/cHV,%
    0.90/2.06/cAV,1.70/2.06/cHV,4.45/2.06/cHV,%
    0.45/2.46/cAV,2.15/2.46/cHV,3.95/2.46/cAV,4.95/2.46/cHV}
    \fill[\c,rounded corners=1pt] (\x,\y) rectangle (\x+0.36,\y+0.18);
  \fill[gray!20,rounded corners=1pt]
    (0.25,0.02)--(0.85,-0.32)--(3.55,1.55)--(2.50,1.55)--cycle;
  \draw[gray!55] (0.25,0.02)--(2.50,1.55);
  \draw[gray!55] (0.85,-0.32)--(3.55,1.55);
  \draw[gray!55] (0.25,0.02)--(0.85,-0.32);
  \begin{scope}[shift={(0.55,-0.15)},rotate=34.48]
    \foreach \s/\c in {0.300/cHV,0.721/cAV,1.141/cHV,1.561/cHV,1.982/cAV}
      \fill[\c,rounded corners=1pt] (\s-0.16,-0.085) rectangle (\s+0.16,0.085);
    \draw[decorate,decoration={brace,amplitude=3pt},black!80] (0.14,0.36) -- (2.14,0.36);
    \node[anchor=south east,inner sep=1pt] at (1.14,0.47) {$Q(t)$};
    \draw[cCtrl,very thick] (2.40,0.30) -- (2.40,-0.30);
    \node[draw=cCtrl,thick,fill=white,rounded corners=1pt,inner sep=1.2pt]
      (signal) at (2.40,-0.52) {%
      \begin{tikzpicture}[x=0.075cm,y=0.075cm]
        \fill[red!75!black] (0,1.4) circle (0.6);
        \fill[yellow!80!orange] (0,0) circle (0.6);
        \fill[green!65!black] (0,-1.4) circle (0.6);
      \end{tikzpicture}};
    \draw[-{Latex[length=1.5mm]},black,very thick] (2.58,0) -- (3.20,0);
  \end{scope}
  \node[cCtrl,anchor=west,inner sep=1pt] at ([xshift=2pt]signal.east) {metering $r(t)$ (control)};
  \node[anchor=west] at (3.36,1.36) {$q_{\ramp}(t)$};
  \draw[-{Latex[length=1.6mm]},cUnc,very thick] (-0.62,2.15)--(-0.10,2.15);
  \node[cUnc,anchor=east,align=right] at (-0.66,2.15)
    {uncertain upstream\\ inflow $\rho_{\mathrm m}(t;\theta^{\mathrm m})$};
  \begin{scope}[shift={(0.55,-0.15)},rotate=34.48]
    \draw[-{Latex[length=1.6mm]},cUnc,very thick] (-0.75,0) -- (-0.03,0);
    \coordinate (dtail) at (-0.79,0);
  \end{scope}
  \node[cUnc,anchor=east,align=right] at (dtail)
    {uncertain demand\\ $d(t;\theta^{\ramp})$};
  \draw[-{Latex[length=1.6mm]},black,very thick] (5.65,2.15)--(6.25,2.15);
  \node[anchor=west] at (6.30,2.15) {free outflow};
  \node[cCtrl,anchor=south] at (4.95,3.55) {$u_{\AV}(x,t)$ (control, Setting~2)};
  \draw[-{Latex[length=1.4mm]},cCtrl] (4.75,3.50) -- (4.13,2.65);
  \fill[cAV,rounded corners=1pt] (5.95,0.95) rectangle (6.31,1.13);
  \node[anchor=west] at (6.36,1.04) {AV};
  \fill[cHV,rounded corners=1pt] (5.95,0.55) rectangle (6.31,0.73);
  \node[anchor=west] at (6.36,0.64) {HV};
\end{tikzpicture}}
\caption{The freeway stretch with mixed AV (blue) and HV (gray)
traffic. The controls are shown in blue and the uncertain inputs in red. The uncertain upstream inflow density
$\rho_{\mathrm m}(t;\theta^{\mathrm m})$ enters the mainline at
$x=0$ and the outflow at $x=L$ is free. Vehicles arriving at the uncertain
demand rate $d(t;\theta^{\ramp})$ queue on the on ramp (queue length
$Q(t)$) and are released at the admitted flow
$q_{\ramp}(t)$, which enters the merge region
$\mathcal D_{\mathrm m}$ distributed along the merge profile
$g_{\ramp}(x)$. The metering rate $r(t)$ is the control in both settings;
in Setting~2 the AV velocity field $u_{\AV}(x,t)$ is additionally
controlled, and in Setting~1 no AVs are present.
}
\label{fig:freeway_setting}
\end{figure}

The traffic states in the objective \eqref{eq:objective} and in the risk
measures of \cref{subsec:risk_measure} evolve according to the coupled
PDE--ODE model, which describes one on ramp discharging into the mainline
over a finite merge region $\mathcal D_{\mathrm m}\subset[0,L]$
(\cref{fig:freeway_setting}).
We build this model in three steps: the extension of the
ARZ model \eqref{eq:arz} to the two vehicle classes, with its initial and
boundary conditions; the ramp queue model; and the uncertain inputs. The
complete model is collected in
\cref{subsec:model_summary}.

\subsubsection{Mixed AV--HV traffic}
In mixed traffic the density splits into the AV density $\rho_{\AV}(x,t)$
and the HV density $\rho_{\HV}(x,t)$, with total density $\rho_{\tot}$,
and each class has its own velocity field, $u_{\AV}(x,t)$ and
$u_{\HV}(x,t)$ \cite{huang2020mixed}. 
In Setting~1 no AVs are present, thus $\rho_{\AV}\equiv0$.
In Setting~2 the AV velocity field
$u_{\AV}$ is prescribed by the controller, so the AV class only needs to follow the
conservation law part of the PDE model. The
dynamics of the HV class still follow the ARZ model \eqref{eq:arz}, in which the equilibrium speed and
the hesitation depend on the total density $\rho_{\tot}$ of the whole traffic, because human drivers respond
to all vehicles around them.
The generalized velocity of the HV class is denoted by $w_{\HV}(x,t)$.
The uncertainty on ramp enters through the source terms
on the right-hand sides. 
The admitted flow $q_{\ramp}(t)$, defined in \eqref{eq:ramp_discharge}, is distributed along the
merge profile
$g_{\ramp}(x)=Z_{\mathrm m}^{-1}\exp\big(-(x-x_{\ramp})^2/(2\sigma_{\mathrm g}^2)\big)$
for $x\in\mathcal D_{\mathrm m}$, where
$Z_{\mathrm m}=\int_{\mathcal D_{\mathrm m}}\exp\big(-(x-x_{\ramp})^2/(2\sigma_{\mathrm g}^2)\big)\,\mathrm dx$
normalizes the profile to
$\int_{\mathcal D_{\mathrm m}}g_{\ramp}(x)\,\mathrm dx=1$. The admitted flow is
split between the classes by the AV penetration rate $\beta\in[0,1]$, the given
fraction of AVs in the admitted flow and in the mainline inflow
($\beta=0$ in Setting~1): 
\begin{subequations}
\label{eq:coupled_dynamics}
\begin{alignat}{2}
  \rho_{\tot}&=\rho_{\AV}+\rho_{\HV}
  &\quad&\text{in }\Omega,
  \label{eq:total_density}\\
  \partial_t\rho_{\AV}+\partial_x(\rho_{\AV}u_{\AV})
  &=\beta\,q_{\ramp}(t)\,g_{\ramp}(x)
  &\quad&\text{in }\Omega,
  \label{eq:av_conservation}\\
  \partial_t\rho_{\HV}+\partial_x(\rho_{\HV}u_{\HV})
  &=(1-\beta)\,q_{\ramp}(t)\,g_{\ramp}(x)
  &\quad&\text{in }\Omega,
  \label{eq:hv_conservation}\\
  \partial_tw_{\HV}+u_{\HV}\partial_xw_{\HV}
  &=\tfrac{1}{\tau}\big(V(\rho_{\tot})-u_{\HV}\big)
  &\quad&\text{in }\Omega,
  \label{eq:hv_velocity}\\
  u_{\HV}&=w_{\HV}-h(\rho_{\tot})
  &\quad&\text{in }\Omega.
  \label{eq:hv_speed}
\end{alignat}
\end{subequations}
Compared with \eqref{eq:arz}, the AV class has only the conservation law
\eqref{eq:av_conservation}, because $u_{\AV}$ is a control. In the HV
equations \eqref{eq:hv_velocity}--\eqref{eq:hv_speed}, $V$ and $h$ are
evaluated at the total density $\rho_{\tot}$. In Setting~1,
$\rho_{\AV}\equiv0$ and \eqref{eq:coupled_dynamics} reduces to
\eqref{eq:arz} with the ramp source.

\paragraph{Initial and boundary conditions}
The initial states are given and deterministic, with the initial fields
$\rho_{\AV,0}$, $\rho_{\HV,0}$, and $w_{\HV,0}$ on $[0,L]$.
The mainline uncertainty enters through the upstream boundary at $x=0$, where the
mainline inflow has the uncertain density
$\rho_{\mathrm m}(t;\theta^{\mathrm m})$ (defined by the Karhunen--Lo\`eve (KL) representation in \eqref{eq:temporal_kl}, $\theta^{\mathrm m}$ represents the corresponding random parameter). This inflow is split between the classes by the AV
penetration rate $\beta$, and the HVs enter at the equilibrium speed
$V(\rho_{\mathrm m}(t;\theta^{\mathrm m}))$.
At the downstream boundary
$x=L$, we use zero-gradient outflow conditions.
In summary, the initial and boundary conditions for the mixed traffic dynamics \eqref{eq:coupled_dynamics} are:
\begin{subequations}
\label{eq:ic_bc}
\begin{alignat}{2}
  \rho_{\AV}(x,0)&=\rho_{\AV,0}(x)
  &\quad&\text{on }[0,L],
  \label{eq:ic_av}\\
  \rho_{\HV}(x,0)&=\rho_{\HV,0}(x)
  &\quad&\text{on }[0,L],
  \label{eq:ic_hv}\\
  w_{\HV}(x,0)&=w_{\HV,0}(x)
  &\quad&\text{on }[0,L],
  \label{eq:ic_w}\\
  \rho_{\AV}(0,t)&=\beta\,\rho_{\mathrm m}(t;\theta^{\mathrm m})
  &\quad&\text{on }(0,T],
  \label{eq:bc_av}\\
  \rho_{\HV}(0,t)&=(1-\beta)\,\rho_{\mathrm m}(t;\theta^{\mathrm m})
  &\quad&\text{on }(0,T],
  \label{eq:bc_hv}\\
  w_{\HV}(0,t)&=V\big(\rho_{\mathrm m}(t;\theta^{\mathrm m})\big)
         +h\big(\rho_{\mathrm m}(t;\theta^{\mathrm m})\big)
  &\quad&\text{on }(0,T],
  \label{eq:bc_w}\\
  \partial_x\rho_{\AV}(L,t)&=\partial_x\rho_{\HV}(L,t)=\partial_xw_{\HV}(L,t)=0
  &\quad&\text{on }(0,T].
  \label{eq:bc_down}
\end{alignat}
\end{subequations}

\subsubsection{Ramp queue model}
The on ramp is described by the uncertain arriving demand $d(t;\theta^{\ramp})$ (defined using KL expansion in \eqref{eq:temporal_kl}), the queue length $Q(t)$, and the admitted flow $q_{\ramp}(t)$. In both settings, the control $r(t)\in[0,1]$ determines the fraction of the maximum ramp flow $q_{\ramp}^{\max}$ released to the mainline:
\begin{subequations}
\label{eq:ramp_queue}
\begin{alignat}{2}
  \dot Q(t)&=d(t;\theta^{\ramp})-q_{\ramp}(t)
  &\quad&\text{on }(0,T],
  \label{eq:queue_dynamics}\\
  q_{\ramp}(t)&=r(t)
  \begin{cases}
    q_{\ramp}^{\max}, & Q(t)>0,\\
    \min\{q_{\ramp}^{\max},d(t;\theta^{\ramp})\}, & Q(t)=0
  \end{cases}
  &\quad&\text{on }(0,T],
  \label{eq:ramp_discharge}\\
  Q(0)&=0.
  \label{eq:ic_q}
\end{alignat}
\end{subequations}
Equation \eqref{eq:queue_dynamics} models the ramp as a point queue, as in
METANET \cite{kotsialos2002metanet}. The queue has no spatial extent, and
its length grows with the arriving demand and shrinks with the admitted
flow. Equation
\eqref{eq:ramp_discharge} states that the meter releases the fraction
$r(t)$ of the ramp capacity whenever a queue is present, and otherwise at
most the arriving demand, so that $Q(t)\geq0$ for all $t$. 
Initially, there is no queue, i.e., the queue length $Q(0)$ is zero as written in \eqref{eq:ic_q}.

\subsubsection{Uncertain inputs}
The two uncertain inputs of \eqref{eq:ramp_queue} and \eqref{eq:ic_bc} are the
on ramp demand $d(t;\theta^{\ramp})$ and the upstream mainline inflow density
$\rho_{\mathrm m}(t;\theta^{\mathrm m})$. Both are modeled by truncated
KL expansions \cite{betz2014numerical} of Gaussian
random fields on $[0,T]$, composed with a smooth positive-part map $s_\varepsilon$ that rules
out negative demands and densities:
\begin{equation}
  \begin{aligned}
    d(t;\theta^{\ramp})
    &=\bar d(t)\,
      s_\varepsilon\Big(1+\sum_{n=1}^{n_{\ramp}}\sqrt{\lambda_{\ramp,n}}\,
      f_{\ramp,n}(t)\,\theta_n^{\ramp}\Big),\\
    \rho_{\mathrm m}(t;\theta^{\mathrm m})
    &=\bar\rho_{\mathrm m}(t)\,
      s_\varepsilon\Big(1+\sum_{n=1}^{n_{\mathrm m}}
      \sqrt{\lambda_{\mathrm m,n}}\,
      f_{\mathrm m,n}(t)\,\theta_n^{\mathrm m}\Big),
  \end{aligned}
  \label{eq:temporal_kl}
\end{equation}
where $\bar d$ and $\bar\rho_{\mathrm m}$ are given nominal profiles.
In \eqref{eq:temporal_kl}, $(\lambda_{\ramp,n},f_{\ramp,n})$ and $(\lambda_{\mathrm m,n},f_{\mathrm m,n})$ are the eigenpairs of the covariance operators with exponential kernels $C_a(t,t')=\sigma_a^2\exp(-|t-t'|/\ell_a)$ on $[0,T]$,
$a\in\{\ramp,\mathrm m\}$, which can be computed analytically.\footnote{The
eigenpairs are obtained by solving an ordinary differential equation for $f_{a,n}$
on $(0,T)$ with the Robin boundary conditions $f_{a,n}'(0)=f_{a,n}(0)/\ell_a$ and
$f_{a,n}'(T)=-f_{a,n}(T)/\ell_a$.}
The truncation orders $n_{\ramp}$ and $n_{\mathrm m}$ and all kernel parameters  used in our numerical experiments are specified in \cref{sec:numerical_experiments}. The
map $s_\varepsilon(x)=\tfrac12\big(x+\sqrt{x^2+4\varepsilon^2}\big)$ is a
smooth approximation of $\max(x,0)$ with a small given $0<\varepsilon\ll1$.
The coefficient vectors $\theta^{\ramp}\sim\mathcal N(0,I_{n_{\ramp}})$ and
$\theta^{\mathrm m}\sim\mathcal N(0,I_{n_{\mathrm m}})$ are independent
standard Gaussian vectors, with $n_\theta=n_{\ramp}+n_{\mathrm m}$.
Stacked as
$\theta=(\theta^{\ramp},\theta^{\mathrm m})
\sim\mathcal N(0,I_{n_\theta})$, they form exactly the standard Gaussian
parameter of \cref{sec:preliminaries}.

\subsection{Traffic risk measures}\label{subsec:risk_measure}

The objective captures average traffic efficiency but does not
restrict the occurrences of extreme traffic events. 
We therefore measure the probability of different traffic risks and directly enforce them as constraints in the optimization, as in \eqref{eq:general_cc} and \eqref{eq:general_cc_individual}.
We
consider the three traffic risks of \cref{subsec:problem_statement}, the density
risk, the queue risk, and the speed difference risk, indexed by $j\in\mathcal J$. Each
risk is quantified by a risk measure $M_j$ that maps the traffic state variables to
a scalar observation.
The corresponding parameter-to-event
map $F_j$ is the composition of $M_j$ with the solutions 
$(\rho_{\tot},u_{\HV},Q)$ of the dynamics
\eqref{eq:coupled_dynamics}--\eqref{eq:ramp_queue}, so that $F_j$ depends on
$U$ and $\theta$ through the state, as stated in \eqref{eq:composition_map}.
The rare event of risk $j$ is that the parameter-to-event map $F_j(U,\theta)$ reaches a given threshold $z_j$, i.e., that $\theta$ falls in the rare event set
$\{F_j(U,\theta)\geq z_j\}$. We then specify the mathematical formulations of these risk measures and parameter-to-event maps.

\subsubsection{Density risk}
The density risk monitors the maximum of total traffic density $\rho_{\tot}$ on a given
monitoring space-time window $\mathcal S_\rho\subset[0,L]\times[0,T]$,
\begin{equation}
  F_\rho(U,\theta):=M_\rho(\rho_{\tot}),
  \qquad
  M_\rho(\rho_{\tot}):=\sup_{(x,t)\in\mathcal S_\rho}\rho_{\tot}(x,t).
  \label{eq:density_risk} \end{equation} The event $\{F_\rho\geq z_\rho\}$ is that the density reaches the level $z_\rho$ somewhere on $\mathcal S_\rho$, which marks congestion and capacity breakdown in the merge region \cite{liu2026traffichealth,lu2024trafficresilience}. 
  
\subsubsection{Queue risk}
The queue risk monitors the maximal ramp queue length $Q$ over a given monitoring time window $\mathcal S_Q\subset[0,T]$: \begin{equation} F_Q(U,\theta):=M_Q(Q), \qquad M_Q(Q):=\sup_{t\in\mathcal S_Q}Q(t). \label{eq:queue_risk} \end{equation} The event $\{F_Q\geq z_Q\}$ is that the queue reaches the storage capacity $z_Q$ of the ramp, the number of vehicles the ramp can hold, and queued vehicles then spill over into the surface network \cite{papageorgiou2002overview,gomes2006actm,gu2022dr_ramp}. 

\subsubsection{Speed difference risk}
The speed difference risk monitors, on a given monitoring space-time window $\mathcal S_v\subset[0,L]\times[0,T]$, the maximal decrease of the HV speed $u_{\HV}$ over a given separation $\ell_v>0$ along the road, i.e., the largest upstream--downstream HV speed difference per unit distance,
\begin{equation} F_v(U,\theta):=M_v(u_{\HV}), \quad M_v(u_{\HV}):=\sup_{(x,t)\in\mathcal S_v} \frac{u_{\HV}(x,t)-u_{\HV}(x+\ell_v,t)}{\ell_v}. \label{eq:speed_risk} \end{equation} 
The event $\{F_v\geq z_v\}$ is that the HV speed drops by more than $z_v$ per unit distance over a monitored road segment. Large spatial speed differences are associated with increased crash risk \cite{lee2002crash,samimi2012sensitivity,haule2021safety}.

In numerical implementation, the suprema and the minimum in \eqref{eq:ramp_discharge} are replaced by smooth approximations, given in \cref{sec:numerical_experiments}, so that each $F_j$ is
differentiable in $U$ and $\theta$.

\subsection{Model summary}\label{subsec:model_summary}

We now summarize our proposed framework for controlling traffic risks, by solving a stochastic optimal control with chance constraints and PDE models. The components in this framework are discussed in the previous subsections: the objective \eqref{eq:objective}, the dynamics \eqref{eq:coupled_dynamics}--\eqref{eq:ramp_queue},
the uncertain inputs \eqref{eq:temporal_kl},
and the risk measures \eqref{eq:density_risk}--\eqref{eq:speed_risk}, and we collect them into one
statement of the chance-constrained optimal control problem. 
The decision variable is the control $U$, which includes the
metering rate $r(t)$ and the AV velocity field
$u_{\AV}(x,t)$ (if in Setting~2).
The chance-constrained optimal control problem in the joint
chance-constrained framework \eqref{eq:general_cc} is 
\begin{subequations}
\label{eq:model_summary}
\small
\newcommand{\mstag}[1]{\text{\scriptsize #1}}
\begin{alignat}{3}
  &
  {\min_{\mathclap{U\in\mathcal U}}}\; &&
  \mathrlap{\E\Big[-\int_0^T\!\!\!\int_0^L\big(\rho_{\AV}u_{\AV}+\rho_{\HV}u_{\HV}\big)\,\mathrm dx\,\mathrm dt}
  &&
  \label{eq:ms_obj}\\*
  &&&\mathrlap{\qquad\qquad
  +\zeta\!\int_0^T\big(1-r(t)\big)\,d(t;\theta^{\ramp})\,\mathrm dt\Big]}
  &&
  \notag\\
  \mstag{(Risk CC)}\ &
  \text{s.t.}\; &&
  \mathrlap{\Prob\Big(\sup_{(x,t)\in\mathcal S_\rho}\big(\rho_{\AV}+\rho_{\HV}\big)(x,t)\geq z_\rho
  \ \cup\ \sup_{t\in\mathcal S_Q}Q(t)\geq z_Q}
  &&
  \label{eq:ms_risk}\\*
  &&&\mathrlap{\qquad\ \cup\ \sup_{(x,t)\in\mathcal S_v}\frac{u_{\HV}(x,t)-u_{\HV}(x+\ell_v,t)}{\ell_v}\geq z_v\Big)\leq\alpha,}
  &&
  \notag\\
  \mstag{(ARZ)}\ &&&
  \partial_t\rho_{\AV}+\partial_x(\rho_{\AV}u_{\AV})=\beta\,q_{\ramp}(t)\,g_{\ramp}(x)
  &\quad&\text{in }\Omega,
  \label{eq:ms_cons_av}\\
  &&&\partial_t\rho_{\HV}+\partial_x(\rho_{\HV}u_{\HV})=(1-\beta)\,q_{\ramp}(t)\,g_{\ramp}(x)
  &\quad&\text{in }\Omega,
  \label{eq:ms_cons_hv}\\
  &&&\partial_tw_{\HV}+u_{\HV}\partial_xw_{\HV}=\tfrac{1}{\tau}\big(V(\rho_{\AV}+\rho_{\HV})-u_{\HV}\big)
  &\quad&\text{in }\Omega,
  \label{eq:ms_arz}\\
  &&&u_{\HV}=w_{\HV}-h(\rho_{\AV}+\rho_{\HV})
  &\quad&\text{in }\Omega,
  \label{eq:ms_arz_u}\\
  \mstag{(IC)}\ &&&
  \rho_{\AV}(x,0)=\rho_{\AV,0}(x),\ \
  \rho_{\HV}(x,0)=\rho_{\HV,0}(x)
  &\quad&\text{on }[0,L],
  \label{eq:ms_ic_rho}\\
  &&&w_{\HV}(x,0)=w_{\HV,0}(x)
  &\quad&\text{on }[0,L],
  \label{eq:ms_ic_w}\\
  \mstag{(BC)}\ &&&
  \rho_{\AV}(0,t)=\beta\,\rho_{\mathrm m}(t;\theta^{\mathrm m})
  &\quad&\text{on }(0,T],
  \label{eq:ms_bc_av}\\
  &&&\rho_{\HV}(0,t)=(1-\beta)\,\rho_{\mathrm m}(t;\theta^{\mathrm m})
  &\quad&\text{on }(0,T],
  \label{eq:ms_bc_hv}\\
  &&&w_{\HV}(0,t)=V\big(\rho_{\mathrm m}(t;\theta^{\mathrm m})\big)+h\big(\rho_{\mathrm m}(t;\theta^{\mathrm m})\big)
  &\quad&\text{on }(0,T],
  \label{eq:ms_bc_w}\\
  &&&\partial_x\rho_{\AV}(L,t)=\partial_x\rho_{\HV}(L,t)=\partial_xw_{\HV}(L,t)=0
  &\quad&\text{on }(0,T],
  \label{eq:ms_bc_down}\\
  \mstag{(Queue)}\ &&&
  \dot Q(t)=d(t;\theta^{\ramp})-q_{\ramp}(t)
  &\quad&\text{on }(0,T],
  \label{eq:ms_queue}\\
  &&&q_{\ramp}(t)=r(t)\begin{cases}q_{\ramp}^{\max},&Q(t)>0\\
  \min\{q_{\ramp}^{\max},d(t;\theta^{\ramp})\},&Q(t)=0\end{cases}
  &\quad&\text{on }(0,T],
  \label{eq:ms_discharge}\\
  &&&Q(0)=0.
  &&
  \label{eq:ms_ic_q}
\end{alignat}
\end{subequations}
The objective row \eqref{eq:ms_obj} is $\E[J(U,\theta)]$ with $J$ from \eqref{eq:objective}.
The (Risk CC) row is the joint chance constraint of
\eqref{eq:general_cc} with the risk measures
\eqref{eq:density_risk}--\eqref{eq:speed_risk} written out. The (ARZ) rows
are the mixed-traffic dynamics \eqref{eq:coupled_dynamics}, the (IC) and (BC)
rows are initial and boundary conditions \eqref{eq:ic_bc} to ARZ, and the (Queue) rows are ODE for the time evolution of queueing length \eqref{eq:ramp_queue},
with the uncertain inputs $d(t;\theta^{\ramp})$ (ramp demand) and
$\rho_{\mathrm m}(t;\theta^{\mathrm m})$ (boundary inflow) given by \eqref{eq:temporal_kl}.

The given quantities in \eqref{eq:model_summary} are the road and horizon
$L$, $T$, $\mathcal D_{\mathrm m}$, $x_{\ramp}$, $\sigma_{\mathrm g}$; the traffic functions and
constants $V$, $h$, $\tau$, $q_{\ramp}^{\max}$, $\beta$, $\zeta$; the
initial fields $\rho_{\AV,0}$, $\rho_{\HV,0}$, $w_{\HV,0}$; the nominal profiles
and kernel parameters of \eqref{eq:temporal_kl}; and the monitoring windows
$\mathcal S_\rho$, $\mathcal S_Q$, $\mathcal S_v$, the separation $\ell_v$,
the thresholds $z_\rho$, $z_Q$, $z_v$, and the risk threshold $\alpha$. The
expectation and the probability are taken over
$\theta\sim\mathcal N(0,I_{n_\theta})$. In Setting~1, $\beta=0$ and
$\rho_{\AV}\equiv0$, so the AV parts of (ARZ), (IC), and
(BC) drop out, and $U=r$ with $\mathcal U=\mathcal U_r$. In
Setting~2, $U=(r,u_{\AV})$, the metering rate together with the AV
velocity field, with $\mathcal U=\mathcal U_r\times\mathcal U_{\AV}$. The individual
formulation \eqref{eq:general_cc_individual} replaces the (Risk CC) row by
the three individual constraints
$\Prob\big(\sup_{\mathcal S_\rho}(\rho_{\AV}+\rho_{\HV})\geq z_\rho\big)\leq\alpha_\rho$,
$\Prob\big(\sup_{\mathcal S_Q}Q\geq z_Q\big)\leq\alpha_Q$, and
$\Prob\big(\sup_{\mathcal S_v}(u_{\HV}(x,t)-u_{\HV}(x+\ell_v,t))/\ell_v\geq z_v\big)\leq\alpha_v$, where the individual risk thresholds $\alpha_\rho$, $\alpha_Q$, $\alpha_v$ are given and satisfy $\alpha_\rho+\alpha_Q+\alpha_v=\alpha$.

The combination of chance constraints and the coupled PDE--ODE model makes solving the chance-constrained optimal control problem \eqref{eq:model_summary} particularly challenging. Sampling-based methods for handling the chance constraints are computationally intractable, as each realization of $\theta$ requires solving the coupled PDE--ODE model and introduces an additional constraint into the optimization problem. Moreover, because the constraint-violation events are rare, accurately estimating their probabilities requires prohibitively many model evaluations. This motivates us to develop a sampling-free method for solving it, utilizing the LDT approximations and reformulations discussed in \Cref{sec:preliminaries}.

\section{Methodology}
\label{sec:methodology}

This section develops a sampling-free methodology for solving the chance-constrained optimal control problem \eqref{eq:model_summary}, in either the joint-chance-constrained framework \eqref{eq:general_cc}
or the multiple-individual-chance-constraint framework \eqref{eq:general_cc_individual}, utilizing the LDT approximations and reformulations discussed in \Cref{sec:preliminaries}.
\Cref{subsec:ldt_reformulation} provides the reformulation of  both frameworks, through the LDT
approximations of \cref{sec:preliminaries}, into single-level nonlinear
optimization problems; \cref{subsec:theoretical_analysis} establishes feasibility guarantees for
their solutions; and \cref{subsec:algorithm} summarizes the algorithm.

\subsection{LDT reformulation of joint chance-constrained optimization}
\label{subsec:ldt_reformulation}
To make use of the LDT reformulation of the single-chance-constrained optimization \eqref{eq:nlp}, we first replace the joint chance constraints in \eqref{eq:general_cc} with several individual chance constraints.
{We introduce the allocation weights
$\omega=(\omega_j)_{j\in\mathcal J}$ with $\omega_j\geq0$ and
$\sum_{j\in\mathcal J}\omega_j=1$, and assign the individual risk threshold
$\alpha\omega_j$ to risk $j$. The weights are optimized together with the
control, and we obtain the problem}
\begin{equation}
\label{eq:split_cc}
{\begin{alignedat}{2}
  &{\min_{\mathclap{U\in\mathcal U,\,\omega}}}\quad && \E\big[J(U,\theta)\big]\\
  &\text{s.t.}\quad
  && \Prob\big(F_j(U,\theta)\geq z_j\big)\leq\alpha\omega_j,
    \qquad j\in\mathcal J,\\
  &&& \sum_{j\in\mathcal J}\omega_j=1,\quad \omega_j\geq0.
\end{alignedat}}
\end{equation}
 Every feasible point of \eqref{eq:split_cc} satisfies the original joint chance constraint of \eqref{eq:general_cc}, 
\begin{equation}
  \Prob\!\left(\bigcup_{j\in\mathcal J}
  \{F_j(U,\theta)\geq z_j\}\right)
  \leq\sum_{j\in\mathcal J}\Prob(F_j(U,\theta)\geq z_j)
  \leq\sum_{j\in\mathcal J}\alpha\omega_j
  =\alpha.
  \label{eq:traffic_union_bound}
\end{equation}
Thus, problem \eqref{eq:split_cc} imposes a stronger requirement than
the original joint-chance-constrained optimization problem \eqref{eq:general_cc}, and it now has
multiple individual chance constraints as
\eqref{eq:general_cc_individual}. If we fix
$\omega_j=\alpha_j/\alpha$, the problem \eqref{eq:split_cc} will become \eqref{eq:general_cc_individual}.

{Each chance constraint of \eqref{eq:split_cc} has the form of the individual
constraint in \eqref{eq:cc_problem}, so the LDT reformulation of
\cref{subsec:cc_prelim} can be applied to it directly. For each risk $j\in\mathcal J$, let
$\theta_j^\star(U,z_j)$ be the LDT optimizer 
of the rare event
$\{F_j(U,\theta)\geq z_j\}$ defined in \eqref{eq:mpp}, and let $k_j\in\{1,2\}$ be the given order of
probability approximation of this risk. Replacing each probability
$\Prob(F_j(U,\theta)\geq z_j)$ in \eqref{eq:split_cc} by its LDT approximation
$\widehat P_{k_j}(U,\theta_j^\star(U,z_j))$ in \eqref{eq:form_sorm_prob},
with $F=F_j$, we obtain the bilevel optimization problem}
\begin{subequations}
\label{eq:bilevel_split}
\begin{alignat}{3}
  &{\min_{\mathclap{U\in\mathcal U,\,\omega}}}\qquad && \E\big[J(U,\theta)\big]
  && \label{eq:bilevel_obj}\\
  &\text{s.t.}\qquad
  && \widehat P_{k_j}\big(U,\theta_j^\star(U,z_j)\big)\leq\alpha\omega_j,
    &&\quad j\in\mathcal J, \label{eq:bilevel_prob}\\
  &&& \theta_j^\star(U,z_j)=\underset{\theta\in\R^{n_\theta}}{\arg\,\min}\;
    \left\{\tfrac{1}{2}\|\theta\|^{2}:F_j(U,\theta)\geq z_j\right\},
    &&\quad j\in\mathcal J, \label{eq:bilevel_lower}\\
  &&& \sum_{j\in\mathcal J}\omega_j=1,\quad \omega_j\geq0.
  && \label{eq:bilevel_alloc}
\end{alignat}
\end{subequations}
As in \eqref{eq:nlp}, we replace each lower-level LDT optimization problem \eqref{eq:bilevel_lower} by its KKT
conditions, with the Lagrange multiplier $\nu_j\geq0$ of risk $j$, and this leads to a single-level optimization problem. The
expectation in the objective is approximated by the average over $N$
independent samples $\theta^{(i)}\sim\mathcal N(0,I_{n_\theta})$
\cite{luedtke2008sample}, which are kept fixed during the optimization; the
chance constraints are evaluated using their LDT approximations and require no sampling. Together, these steps 
relax \eqref{eq:bilevel_split} to the following single-level deterministic optimization problem, denoted by \LDTJ{},

\noindent\textbf{\LDTJ{}}
\begin{subequations}
\label{eq:nlp_ria}
\begin{alignat}{3}
  &
  {\operatorname*{minimize}_{\mathclap{U\in\mathcal U,\,\omega,\,\{\theta_j^\star,\nu_j\}_{j\in\mathcal J}}}}
  \qquad && {\frac{1}{N}\sum_{i=1}^{N}J\big(U,\theta^{(i)}\big)}
  && \label{eq:nlpr_obj}\\
  & {\text{subject to}}\qquad
  && {\widehat P_{k_j}(U,\theta_j^\star)\leq\alpha\omega_j,}
    &&\quad {j\in\mathcal J,} \label{eq:nlpr_prob}\\
  &&& {F_j(U,\theta_j^\star)=z_j,}
    &&\quad {j\in\mathcal J,} \label{eq:nlpr_limit}\\
  &&& {\theta_j^\star=\nu_j\nabla_\theta F_j(U,\theta_j^\star),
    \quad \nu_j\geq0,}
    &&\quad {j\in\mathcal J,} \label{eq:nlpr_stat}\\
  &&& {\sum_{j\in\mathcal J}\omega_j=1,
    \quad \omega_j\geq0.}
    && \label{eq:nlpr_alloc}
\end{alignat}
\end{subequations}
Constraint \eqref{eq:nlpr_prob} bounds the LDT approximation of each risk occurrence probability
by its individual risk threshold. Constraint \eqref{eq:nlpr_limit} enforces
the LDT optimizer $\theta_j^\star$ lying on the boundary of the rare event set of risk $j$,
and \eqref{eq:nlpr_stat} is the first-order optimality condition
of its LDT optimization problem.
Constraint \eqref{eq:nlpr_alloc} on the weights ensures the sum of the LDT approximations of the total risk probability is bounded by $\alpha$, i.e., satisfying the joint chance
constraint of \eqref{eq:general_cc} through the union bound
\eqref{eq:traffic_union_bound}. 

Following the same reformulation as for the joint chance
constraint, we reformulate problem \eqref{eq:general_cc_individual} with multiple individual chance
constraints in the same way. The only difference is that its individual risk thresholds $\alpha_j$ are prescribed, so the allocation weights are fixed at $\omega_j=\alpha_j/\alpha$.
The
resulting optimization problem is the following, referred to as \LDTI{}:

\noindent\textbf{\LDTI{}}
\begin{subequations}
\label{eq:nlp_traffic_ind}
\allowdisplaybreaks
\begin{alignat}{3}
  &
  {\operatorname*{minimize}_{\mathclap{U\in\mathcal U,\,\{\theta_j^\star,\nu_j\}_{j\in\mathcal J}}}}
  \qquad && \frac{1}{N}\sum_{i=1}^{N}J\big(U,\theta^{(i)}\big)
  && \label{eq:nlpi_obj}\\
  & {\text{subject to}}\qquad
  && \widehat P_{k_j}(U,\theta_j^\star)\leq\alpha_j,
    &&\quad j\in\mathcal J, \label{eq:nlpi_prob}\\
  &&& F_j(U,\theta_j^\star)=z_j,
    &&\quad j\in\mathcal J, \label{eq:nlpi_phys}\\
  &&& \theta_j^\star=\nu_j\nabla_\theta F_j(U,\theta_j^\star),
    \quad \nu_j\geq0,
    &&\quad j\in\mathcal J. \label{eq:nlpi_stat}
\end{alignat}
\end{subequations}

\LDTJ{} and \LDTI{} differ only in how the individual risk thresholds are chosen. \LDTJ{}
determines them as $\alpha\omega_j$ within the optimization, subject to \eqref{eq:nlpr_alloc}, whereas
\LDTI{} fixes them at the given $\alpha_j$. Both 
optimization problems are compared in
\cref{sec:numerical_experiments}.

Note that \LDTJ{} and \LDTI{} are just relaxations of \eqref{eq:bilevel_split} by enforcing only the KKT (first-order optimality) conditions, 
thus a gradient-based solver applied to
either problem may only converge to a stationary point to the original lower-level optimization problem \eqref{eq:bilevel_lower}
that is not the LDT optimizer
$\theta_j^\star(U,z_j)$. 
We need further checks and treatment to ensure that the solutions correspond to the minimizer by exploiting the second-order optimality condition (curvature
condition \eqref{eq:order_condition}, see \cref{subsec:algorithm} for more details).
Another issue comes from the nonconvexity of the lower-level optimization problem, which means the solutions $\theta_j^\star$ (even with the second-order optimality) might be a local minimizer to the LDT optimization, i.e., 
they are points on the rare event set boundary that are
farther from the origin than the global LDT optimizer. The probability approximation at such a point can be smaller than at the LDT optimizer, making our LDT approximations underestimate the rare event probability. 
Constraint \eqref{eq:nlpr_prob} or \eqref{eq:nlpi_prob} can then hold even when the approximation at the global LDT optimizer exceeds the individual risk threshold, and the resulting control can violate the chance constraint of risk $j$ in
\eqref{eq:split_cc} or \eqref{eq:general_cc_individual}. In \cref{subsec:algorithm}, we choose
the starting point of the solver to make such points less likely.

\subsection{Theoretical analysis}
\label{subsec:theoretical_analysis}
\begingroup\renewcommand{\LDTI}{\mbox{[LDT-MI]}}%
\Cref{subsec:ldt_reformulation} obtains \LDTJ{} \eqref{eq:nlp_ria} and
\LDTI{} \eqref{eq:nlp_traffic_ind} from the original chance-constrained
optimization problems \eqref{eq:general_cc} and
\eqref{eq:general_cc_individual} through approximations and relaxations. We
now state sufficient conditions under which a feasible point of \LDTJ{} or
\LDTI{} is feasible for the original problems
(\cref{thm:form_feasibility,thm:sorm_feasibility,cor:feasibility}). We then show that,
under the conditions of \cref{thm:form_feasibility,thm:sorm_feasibility},
{the feasible points and the
local solutions of \LDTJ{} or \LDTI{} correspond to
those of the bilevel optimization problem} \eqref{eq:bilevel_split}
(\cref{thm:single_level}).
Finally, as in \cite[Theorem~3.4]{tong2022rare}, we show that \LDTJ{} and
\LDTI{} are asymptotic reformulations of the original joint-chance-constrained optimization \eqref{eq:split_cc} and multiple-individual-chance-constrained optimization
\eqref{eq:general_cc_individual} as the thresholds $z_j$ tend to infinity
(\cref{cor:log_asymptotics,cor:asymptotic}). The proofs are given in
\ref{app:proofs}.

Throughout this subsection, every parameter-to-event map $F_j$ is twice
continuously differentiable in $(U,\theta)$, and the risk thresholds satisfy
$\alpha<\tfrac12$ and $\alpha_j<\tfrac12$.

\begin{lemma}[FORM bound]
\label{thm:form_feasibility}
Let $U$, the points $\{\theta_j^\star\}_{j\in\mathcal J}$, and the multipliers
$\{\nu_j\}_{j\in\mathcal J}$ belong to a feasible point of \LDTJ{}
\eqref{eq:nlp_ria} or of \LDTI{} \eqref{eq:nlp_traffic_ind}.
If the rare event set $\{\theta:F_j(U,\theta)\geq z_j\}$ of a risk $j$ is
contained in the half-space
\begin{equation}
  \mathcal H_j=\big\{\theta\in\R^{n_\theta}:
  \nabla_\theta F_j(U,\theta_j^\star)^{\!\top}(\theta-\theta_j^\star)\geq0\big\},
  \label{eq:tangent_dominance}
\end{equation}
then
\begin{equation}
  \Prob\big(F_j(U,\theta)\geq z_j\big)\leq\widehat P_1(U,\theta_j^\star),
  \label{eq:form_marginal_bound}
\end{equation}
and $\theta_j^\star$ is the unique LDT optimizer $\theta_j^\star(U,z_j)$ of
risk $j$.
\end{lemma}

Condition \eqref{eq:tangent_dominance} holds when $F_j(U,\cdot)$ is
concave, which is the condition assumed in \cite{tong2022rare}, and more
generally when the rare event set of risk $j$ is convex.

For the second-order guarantee, the parabolic approximation around $\theta_j^\star$ is, for $\theta\in\R^{n_\theta}$,
\begin{equation}
\begin{aligned}
  \widetilde{\mathcal T}_{j}(U,\theta;\theta_j^\star)
  ={}&F_j(U,\theta_j^\star)
   +\nabla_\theta F_j(U,\theta_j^\star)^{\!\top}(\theta-\theta_j^\star)\\
   &+\tfrac12(\theta-\theta_j^\star)^{\!\top}
    H_{\mathrm{LDT},j}\,(\theta-\theta_j^\star),
\end{aligned}
  \label{eq:parabolic_model}
\end{equation}
where $H_{\mathrm{LDT},j}$ is the projected Hessian \eqref{eq:sorm_H} of
$F_j$ at $\theta_j^\star$. Since
$F_j(U,\theta_j^\star)=z_j$, the set
$\{\theta:\widetilde{\mathcal T}_{j}(U,\theta;\theta_j^\star)\geq z_j\}$ is
bounded by the paraboloid approximating the rare event boundary of risk $j$ at
$\theta_j^\star$.

\begin{lemma}[SORM bound]
\label{thm:sorm_feasibility}
Let $U$, the points $\{\theta_j^\star\}_{j\in\mathcal J}$, and the
multipliers $\{\nu_j\}_{j\in\mathcal J}$ belong to a feasible point of \LDTJ{}
\eqref{eq:nlp_ria} or of \LDTI{} \eqref{eq:nlp_traffic_ind}, and let
$\kappa_{j,i}$, $i=1,\dots,n_\theta-1$, be the eigenvalues of
$H_{\mathrm{LDT},j}$, one for the curvature of the rare event boundary of risk
$j$ at $\theta_j^\star$ in each tangent direction. If, for a risk
$j$, $\theta_j^\star$ satisfies the curvature condition
\begin{equation}
  \nu_j\max_{1\leq i\leq n_\theta-1}\kappa_{j,i}<1
  \label{eq:order_condition}
\end{equation}
and the
parabolic-{bounded}
condition 
\begin{equation}
  \big\{\theta:F_j(U,\theta)\geq z_j\big\}\subseteq
  \big\{\theta:\widetilde{\mathcal T}_{j}(U,\theta;\theta_j^\star)\geq z_j\big\},
  \label{eq:parabolic_dominance}
\end{equation}
then
\begin{equation}
  \Prob\big(F_j(U,\theta)\geq z_j\big)
  \leq\Prob\big(\widetilde{\mathcal T}_{j}(U,\theta;\theta_j^\star)\geq z_j\big)
  \leq\widehat P_2(U,\theta_j^\star),
  \label{eq:sorm_marginal_bound}
\end{equation}
and $\theta_j^\star$ is the unique LDT optimizer $\theta_j^\star(U,z_j)$ of
risk $j$.
\end{lemma}

Condition \eqref{eq:parabolic_dominance} requires the rare event set of
risk $j$ to lie in the region bounded by the paraboloid approximating its
boundary at $\theta_j^\star$. With $H_{\mathrm{LDT},j}=0$, this region is the
half-space $\mathcal H_j$ of \eqref{eq:tangent_dominance}. The curvature
condition \eqref{eq:order_condition} is the second-order sufficient optimality
condition of the LDT optimization problem at $\theta_j^\star$. Under it, every
factor $1-\nu_j\kappa_{j,i}$ is positive, so the SORM approximation
\eqref{eq:form_sorm_prob_sorm} is finite and positive. \Cref{subsec:algorithm}
describes how \eqref{eq:order_condition} is checked and enforced.

\begin{corollary}[Feasibility for the original problems]
\label{cor:feasibility}
Let $U$, the points $\{\theta_j^\star\}_{j\in\mathcal J}$, and the
multipliers $\{\nu_j\}_{j\in\mathcal J}$ belong to a feasible point of \LDTJ{}
\eqref{eq:nlp_ria} or of \LDTI{} \eqref{eq:nlp_traffic_ind}. If, for every
risk $j$, $\theta_j^\star$ satisfies the condition of
\cref{thm:form_feasibility} when $k_j=1$ and the conditions of
\cref{thm:sorm_feasibility} when $k_j=2$, then $U$ is feasible for
\eqref{eq:general_cc} in the case of \LDTJ{} and for
\eqref{eq:general_cc_individual} in the case of \LDTI{}.
\end{corollary}

For one chance
constraint, \cite[Theorem~3.4]{tong2022rare} relates the feasible points of
the bilevel optimization problem and of its KKT reformulation. We now relate
{the feasible points and} the local solutions of \LDTJ{} and \LDTI{}
to those of the bilevel optimization problem \eqref{eq:bilevel_split}.

\begin{theorem}[Relation to the bilevel optimization problem]
\label{thm:single_level}
The feasible points and the local solutions of \LDTJ{} \eqref{eq:nlp_ria} and
of the bilevel optimization problem \eqref{eq:bilevel_split} are related as
follows.
\begin{enumerate}[label=(\alph*)]
  \item Let $(U,\omega)$ be a feasible point of the bilevel optimization
  problem \eqref{eq:bilevel_split} with
  $\nabla_\theta F_j(U,\theta_j^\star(U,z_j))\neq0$ for every $j\in\mathcal J$.
  Then $(U,\omega)$, the LDT optimizers $\theta_j^\star(U,z_j)$, and their
  Lagrange multipliers $\nu_j$ form a feasible point of \LDTJ{}.
  \item Let $(U,\omega,\allowbreak\{\theta_j^\star,\nu_j\}_{j\in\mathcal J})$ be
  a feasible point of \LDTJ{} at which, for every $j\in\mathcal J$,
  $\theta_j^\star$ satisfies the condition of \cref{thm:form_feasibility} when
  $k_j=1$ and the conditions of \cref{thm:sorm_feasibility} when $k_j=2$. Then
  $\theta_j^\star=\theta_j^\star(U,z_j)$ for every $j$, and $(U,\omega)$ is a
  feasible point of \eqref{eq:bilevel_split}.
  \item Let $(\bar U,\bar\omega,\allowbreak\{\bar\theta_j,\bar\nu_j\}_{j\in\mathcal J})$
  be a feasible point of \LDTJ{} that satisfies the conditions of (b). If it is
  a local solution of \LDTJ{}, then $(\bar U,\bar\omega)$ is a local solution
  of \eqref{eq:bilevel_split} with the sample-average objective
  $\frac1N\sum_{i=1}^NJ(U,\theta^{(i)})$ of \eqref{eq:nlpr_obj}. Conversely,
  if $(\bar U,\bar\omega)$ is a local solution of \eqref{eq:bilevel_split}
  with this objective and every feasible point of \LDTJ{} in a neighborhood of
  $(\bar U,\bar\omega,\allowbreak\{\bar\theta_j,\bar\nu_j\}_{j\in\mathcal J})$
  satisfies the conditions of (b), then this point is a local solution of
  \LDTJ{}.
\end{enumerate}
The same holds for \LDTI{} \eqref{eq:nlp_traffic_ind} and the bilevel
optimization problem \eqref{eq:bilevel_split} with the weights fixed at
$\omega_j=\alpha_j/\alpha$.
\end{theorem}

Parts (a) and (b) correspond to claims 1 and 2 of
\cite[Theorem~3.4]{tong2022rare}.

\begin{lemma}[Logarithmic asymptotics]
\label{cor:log_asymptotics}
Fix $U\in\mathcal U$ and a risk $j\in\mathcal J$. Suppose that, for every
sufficiently large threshold $z_j$, the following conditions hold at a feasible
point of \LDTJ{} \eqref{eq:nlp_ria} or of \LDTI{} \eqref{eq:nlp_traffic_ind}
with control $U$:
\begin{enumerate}[label=(\roman*)]
  \item when $k_j=1$, the rare event set $\{\theta:F_j(U,\theta)\geq z_j\}$
  lies in the half-space $\mathcal H_j$ of \eqref{eq:tangent_dominance}; when
  $k_j=2$, it lies in the region
  $\{\theta:\widetilde{\mathcal T}_j(U,\theta;\theta_j^\star)\geq z_j\}$ of
  \eqref{eq:parabolic_dominance}, and
  $\nu_j\max_{1\leq i\leq n_\theta-1}\kappa_{j,i}\leq1-\delta$ for a fixed
  $\delta\in(0,1)$;
  \item the rare event set contains the ball of radius $R$ centered at
  $\theta_j^\star+R\,\theta_j^\star/\|\theta_j^\star\|_2$, for a fixed $R>0$.
\end{enumerate}
Then the LDT approximation in the probability constraint of risk $j$ of
\LDTJ{} or \LDTI{} and the probability in the chance constraint of risk $j$ of
\eqref{eq:split_cc} or \eqref{eq:general_cc_individual} agree on the
logarithmic scale:
\begin{equation}
  \widehat P_{k_j}(U,\theta_j^\star)\;\asymp\;\Prob\big(F_j(U,\theta)\geq z_j\big)
  \quad\text{as } z_j\to\infty.
  \label{eq:asymptotic_reformulation}
\end{equation}
\end{lemma}

Condition (i) gives the upper bound
$\Prob(F_j(U,\theta)\geq z_j)\leq\widehat P_{k_j}(U,\theta_j^\star)$ through
\cref{thm:form_feasibility,thm:sorm_feasibility}, and the margin $\delta$ keeps
the curvature factor of the second-order approximation
\eqref{eq:form_sorm_prob_sorm} bounded as $z_j\to\infty$. Condition (ii) gives a
lower bound on the probability with the same exponential rate as its LDT
approximation. It holds when $\nabla_\theta F_j(U,\cdot)$ is Lipschitz
continuous with a constant at most $\|\nabla_\theta F_j(U,\theta_j^\star)\|_2/R$,
as assumed in (C2) of \cite[Theorem~3.3]{tong2022rare}, because the first-order
Taylor expansion of $F_j(U,\cdot)$ at $\theta_j^\star$ with this Lipschitz bound
gives $F_j(U,\theta)\geq z_j$ on the ball.

\begin{corollary}[Asymptotic reformulation]
\label{cor:asymptotic}
Suppose that, for every $U\in\mathcal U$ and every risk $j\in\mathcal J$, the
conditions of \cref{cor:log_asymptotics} hold at every feasible point of \LDTJ{}
or of \LDTI{} with control $U$. Then, as in \cite[Theorem~3.4]{tong2022rare},
\LDTJ{} and \LDTI{} are asymptotic reformulations of \eqref{eq:split_cc} and
\eqref{eq:general_cc_individual} as the thresholds $z_j$ tend to infinity.
\end{corollary}

\endgroup

\subsection{Algorithm}
\label{subsec:algorithm}

As discussed at the end of \cref{subsec:ldt_reformulation}, the reformulations \LDTJ{} and \LDTI{} may converge to points that are not optimizers or are only local rather than global optimizers of the underlying LDT optimization problems. To address these issues, we propose a two-stage algorithm. 
In the first stage, \Cref{alg:ldt_cc} uses pre-stage initialization of the control and the LDT optimizers before solving \eqref{eq:nlp_ria} or \eqref{eq:nlp_traffic_ind} with chance constraints, aiming to improve convergence toward a global minimizer. 
In the second stage, \Cref{alg:refine} checks the curvature (second-order optimality) condition \eqref{eq:order_condition} at each LDT optimizer and refines the solution accordingly by directly enforcing the curvature constraints. \Cref{thm:sorm_feasibility} requires the curvature condition \eqref{eq:order_condition} for the SORM bound, and \cref{thm:single_level} requires it for the correspondence to the bilevel optimization problem.

To make it less likely that a gradient-based solver stops at a point farther from the origin
than the LDT optimizer, as described at the end of \cref{subsec:ldt_reformulation}, \cref{alg:ldt_cc} solves \LDTJ{} or \LDTI{} by first finding an initialization and then iterating with an
implicit method. For the initialization, it solves an unconstrained optimization by minimizing only the objective \eqref{eq:nlpr_obj} over $U\in\mathcal U$
without the constraints \eqref{eq:nlpr_prob}--\eqref{eq:nlpr_alloc} or \eqref{eq:nlpi_prob}--\eqref{eq:nlpi_stat} 
to obtain the reference control $U^0$.
Then, for every risk, it solves the LDT optimization \eqref{eq:mpp} with $F(U^0, \cdot)$ using a multi-start
search to enforce global optimality and choosing the solution closest to the origin as the initial value $\theta_j^0$ of the
LDT optimizer $\theta_j^\star$.
It then solves the optimization  \LDTJ{} \eqref{eq:nlp_ria} or \LDTI{}
\eqref{eq:nlp_traffic_ind} %
initialized at $U^0$ and $\theta_j^0$, with the following implicit method to enforce the equality constraints.

The implicit method only updates $U$ (and $\omega$) in each optimization iteration and determines the other variables $\theta_j^\star$ and $\nu_j$ implicitly through the solutions to the nonlinear system of the equality constraints \eqref{eq:nlpr_limit} and \eqref{eq:nlpr_stat} given $U$.
For a given control $U$, \eqref{eq:nlpr_limit} and
\eqref{eq:nlpr_stat} are $n_\theta+1$ equations in the $n_\theta+1$ unknowns
$\theta_j^\star$ and $\nu_j$ of risk $j$. To enforce $\nu_j\geq0$, we write $\nu_j=e^{s_j}$ and solve
these equations for $\theta_j^\star$ and $s_j\in\R$. We regard $\theta_j^\star(U)$ and $\nu_j(U)$ as
functions of $U$ determined by these equations.
The probability approximation $\widehat P_{k_j}(U,\theta_j^\star)$ in \eqref{eq:nlpr_prob} is then always
evaluated at a point $\theta_j^\star(U)$ that lies on the rare event boundary and satisfies the first-order
optimality condition. 
Thus, the implicit method for \LDTJ{} is to solve the following reduced problem
\begin{equation}
\label{eq:nlp_reduced}
\begin{alignedat}{2}
  &{\min_{\mathclap{U\in\mathcal U,\,\omega}}}\quad && \frac{1}{N}\sum_{i=1}^{N}J\big(U,\theta^{(i)}\big)\\
  &\text{s.t.}\quad
  && \widehat P_{k_j}(U,\theta_j^\star(U))\leq\alpha\omega_j,\qquad j\in\mathcal J,\\
  &&& \sum_{j\in\mathcal J}\omega_j=1,\quad \omega_j\geq0,
\end{alignedat}
\end{equation}
where $\theta_j^\star$ and $\nu_j$ are computed from $U$ by solving
\eqref{eq:nlpr_limit}--\eqref{eq:nlpr_stat}, or \eqref{eq:nlpi_phys}--\eqref{eq:nlpi_stat}
for \LDTI{}. The decision variables are thus reduced to $U$ and $\omega$
for \LDTJ{}, and to $U$ only for \LDTI{}, whose weights are fixed at
$\omega_j=\alpha_j/\alpha$. 
This reduced optimization problem can be solved using any off-the-shelf nonlinear gradient-based solver, for example IPOPT \cite{wachter2006implementation}.
At each iterate $U^{k}$, we first solve \eqref{eq:nlpr_limit}--\eqref{eq:nlpr_stat} implicitly by a
Newton-type method starting from $(\theta_j^k,\nu_j^k)$, and then compute $U^{k+1}$ using the solution and its derivatives with respect to $U$, as in lines~\ref{step:solve}--\ref{step:inner} of \cref{alg:ldt_cc}. Hence
the solution $\theta_j^\star(U)$ of the equality constraints moves continuously with the control from $\theta_j^0$ and is less likely to
stop at a point farther from the origin than the LDT optimizer $\theta_j^\star(U,z_j)$.

\begin{algorithm}[!htbp]
\color{black}
\small
\caption{Optimization with joint/multiple chance constraints, solved by LDT
approximation and single-level reformulation}
\label{alg:ldt_cc}
\begin{algorithmic}[1]
\State \textbf{Input:} 
objective function $J$; parameter-to-event maps $F_j$ and thresholds $z_j$ of
  the risks; risk threshold $\alpha$ (\LDTJ{}) or individual risk thresholds
  $\alpha_j$ (\LDTI{}); sample size $N$ of the objective \eqref{eq:nlpr_obj}; orders of probability approximation $k_j$
\State \textbf{Precomputation:} draw $N$ independent samples
  $\theta^{(i)}\sim\mathcal N(0,I_{n_\theta})$, $i=1,\dots,N$, of the
  uncertain inputs \eqref{eq:temporal_kl} 
\State \textbf{Initialization of the control:} minimize
  \eqref{eq:nlpr_obj} over $U\in\mathcal U$, without the risk constraints,
  obtain the reference control $U^0$
\State \textbf{Initialization of the LDT optimizers:}
\For{$j\in\mathcal J$}
  \State Solve
  the LDT optimization problem \eqref{eq:mpp} with $F_j(U^0, \cdot)$ and $z_j$ from
    several starting points, and choose $\theta_j^0$ at the candidate solutions
    closest to the origin with $\theta_j^0\neq0$ and
    $\nabla_\theta F_j(U^0,\theta_j^0)\neq0$ 
  \State Set
    $\nu_j^0=\|\theta_j^0\|/\|\nabla_\theta F_j(U^0,\theta_j^0)\|$,
    and $\omega_j^0=1/|\mathcal J|$ for \LDTJ{} 
\EndFor
\State \label{step:solve} \textbf{Solve:} 
\For{$k=0,1,2,\dots$}
  \For{$j\in\mathcal J$}
    \State Solve \eqref{eq:nlpr_limit}--\eqref{eq:nlpr_stat} for \LDTJ{}, or \eqref{eq:nlpi_phys}--\eqref{eq:nlpi_stat}
      for \LDTI{}, with $U=U^{k}$ by a Newton-type method starting from $(\theta_j^k,\nu_j^k)$,
      and obtain $(\theta_j^{k+1},\nu_j^{k+1})$
  \EndFor
  \State Leave the loop if the optimality condition of \eqref{eq:nlp_reduced} holds
  \State \label{step:inner} Compute the next iterate $(U^{k+1},\omega^{k+1})$ for the reduced problem \eqref{eq:nlp_reduced}
    from $(U^k,\omega^k)$ (only  $U^{k+1}$ and $U^k$ for \LDTI{}), using $\theta_j^{k+1}$
    and their
    derivatives with respect to $U$
\EndFor
\State \textbf{Output:} control $U^\star$, allocation weights $\omega^\star$ for \LDTJ{}, LDT optimizers $\theta_j^\star$, and multipliers $\nu_j^\star$
\end{algorithmic}
\end{algorithm}

As discussed in \cref{subsec:ldt_reformulation}, a solution of \eqref{eq:nlp_ria} or
\eqref{eq:nlp_traffic_ind} from \Cref{alg:ldt_cc} satisfies only the first-order optimality condition of \eqref{eq:mpp}, so the corresponding
$\theta_j^\star$ may not be the LDT minimizer, it needs to further satisfy the second-order optimality condition. %
This leads to a check and refinement stage after \Cref{alg:ldt_cc}, by looking at the curvature information at $\theta_j^\star$.
Every LDT optimizer satisfies the 
second-order necessary optimality condition \cite{nocedal2006numerical} of \eqref{eq:mpp}, which requires $I_{n_\theta}-\nu_jH_{\mathrm{LDT},j}$ to be positive semidefinite, that is, $\nu_j\kappa_{j,i}\leq1$ for every $i$. The SORM approximation \eqref{eq:form_sorm_prob_sorm} also requires this condition, but with strict inequality. Its correction term
$\prod_{i=1}^{n_\theta-1}(1-\nu_j\kappa_{j,i})^{-1/2}$ is well defined only if $\nu_j\kappa_{j,i}<1$ for every $i$, and it grows without bound as the largest $\nu_j\kappa_{j,i}$ approaches $1$.
In addition to the constraints of \LDTJ{} and \LDTI{}, we therefore enforce 
the curvature condition \eqref{eq:order_condition}, i.e., the second-order sufficient optimality condition,
to satisfy these requirements.

Enforcing \eqref{eq:order_condition} as a constraint requires third-order derivatives of $F_j$ at every iterate, so it increases the computation time and can make the iterations harder to converge. In order to tackle it, we therefore separate \Cref{alg:refine} from \Cref{alg:ldt_cc} as a check and refinement stage, check \eqref{eq:order_condition} sequentially for each $j$ at the solution and add it 
only for the risks that violate it, and solve the problem again.
The output of \cref{alg:refine} is a feasible point of \LDTJ{} \eqref{eq:nlp_ria} or \LDTI{}
\eqref{eq:nlp_traffic_ind} at which the curvature condition \eqref{eq:order_condition} holds for every $j\in\mathcal J$, as required by \cref{thm:sorm_feasibility,thm:single_level}.

\begin{algorithm}[!htbp]
\color{black}
\small
\caption{Refinement of the solution of \cref{alg:ldt_cc} by the curvature condition}
\label{alg:refine}
\begin{algorithmic}[1]
\State \textbf{Input:} inputs and output of \cref{alg:ldt_cc}
\While{true}
  \State \label{step:check} \textbf{Check:} evaluate the curvature condition \eqref{eq:order_condition} at each LDT optimizer $\theta_j^\star$;
    leave the loop if it holds for every $j\in\mathcal J$
  \State \textbf{Refinement:} add \eqref{eq:order_condition} as 
  an extra constraint 
  to the optimization  problem \LDTJ{} or \LDTI{}
    for every risk $j$ that violates it
  \State Solve \LDTJ{} or \LDTI{} with the extra constraints as in
    lines~\ref{step:solve}--\ref{step:inner} of \cref{alg:ldt_cc}, initialized at the current
    $U$ and, for \LDTJ{}, $\omega$
\EndWhile
\State \textbf{Output:} optimal control solution $U^\star$
\end{algorithmic}
\end{algorithm}

\section{Numerical experiments}
\label{sec:numerical_experiments}\begingroup\renewcommand{\LDTI}{\mbox{[LDT-MI]}}%

In this section, we run numerical experiments to validate the performance of the proposed \LDTJ{} and
\LDTI{} in two control settings mentioned in \cref{subsubsec:control_variables}
(see \Cref{tab:experiments}). \Cref{tab:parameters} in \ref{app:parameters} lists the parameters used in both
settings, and \cref{subsec:results_setting1,subsec:results_setting2} give the AV
penetration rate, the speed bounds, and the risk thresholds of each setting.

\begin{table}[!ht]
\centering
\caption{Summary of the numerical experiments}
\label{tab:experiments}
\footnotesize
\setlength{\tabcolsep}{4pt}
\renewcommand{\arraystretch}{1.1}
\begin{tabular}{@{}lllll@{}}
\toprule
Section & Traffic & Control & Setup & Goal \\
\midrule
\ref{subsubsec:setting1_comparison} & HV & $r$ & $\alpha=0.2\%$, $0.5\%$, $5\%$ & Performance comparison \\
\ref{subsubsec:setting1_seeds} & HV & $r$ & $\alpha=0.5\%$, $5\%$, five seeds & Sensitivity to the random seed \\
\midrule
\ref{subsubsec:setting2_comparison} & HV and AV & $r$, $u_{\AV}$ & $\alpha=0.5\%$, $\beta=0.29$ & Performance comparison \\
\ref{subsubsec:setting2_penetration} & HV and AV & $r$, $u_{\AV}$ & $\alpha=0.5\%$, $\beta=0.15$, $0.29$ & Sensitivity to $\beta$ \\
\bottomrule
\end{tabular}
\end{table}

\paragraph{Baselines}
We compare our methods against three baselines:
ALINEA, CVaR, and Scenario-MinMax.
\begin{itemize}
\item \emph{ALINEA} \cite{papageorgiou1991alinea} is a feedback ramp
metering law that regulates the density on the monitored road section to a
set point. At each time step
$t_k=k\Delta t$ of the time discretization, it updates the metering rate by
\begin{equation}
  r(t_{k+1})
  =\max\Big\{\Pi_{[r_{\min},1]}\Big(r(t_k)
  +K_R\big(\hat\rho-\rho_{\mathrm{meas}}(t_k)\big)\Big),\;
  r_Q(t_k)\Big\},
  \label{eq:alinea}
\end{equation}
where $K_R>0$ is a given gain, $\hat\rho$ is a given set point,
$\rho_{\mathrm{meas}}(t_k)$ is the mean total density on the monitored road
section $[0.35,0.6]$ at time $t_k$, $\Pi_{[r_{\min},1]}$ is the projection onto
$[r_{\min},1]$ with a given lower bound $r_{\min}\in(0,1)$, and the queue
override $r_Q(t_k)\in[0,1]$ is the smallest metering rate that keeps the ramp
queue predicted for the next time step at or below $z_Q$
(\ref{app:parameters}) \cite{papageorgiou2002overview}.
\item \emph{CVaR} \cite{rockafellar2002conditional,kouri2016cvar} adds to
the expected objective a weighted conditional value-at-risk of a function $G$
that combines the three risks. The conditional value-at-risk at the level
$1-\alpha$ is the average of $G$ over the worst $\alpha$ fraction of outcomes.
In the Rockafellar and Uryasev form, CVaR solves
\begin{equation}
  \min_{U\in\mathcal U,\,\xi\in\R}\;
  \E\big[J(U,\theta)\big]
  +W_{\mathrm{CVaR}}\Big(\xi+\frac1\alpha\,
  \E\big[(G(U,\theta)-\xi)_+\big]\Big),
  \label{eq:cvar_num}
\end{equation}
where $W_{\mathrm{CVaR}}>0$ is a given weight, $\xi$ is an auxiliary
variable, $(y)_+=\max(y,0)$, and
\begin{equation}
  G(U,\theta)
  =\max_{j\in\mathcal J}\,c_j\big(F_j(U,\theta)-z_j\big).
  \label{eq:joint_excess}
\end{equation}
The function $G$ is the maximum of the weighted excesses $c_j(F_j(U,\theta)-z_j)$
over $j\in\mathcal J$, with given weights $c_j>0$ that scale the
three excesses to comparable magnitudes.
\item \emph{Scenario-MinMax} \cite{liu2014robustmpc} minimizes the objective
under the worst of $N_{\mathrm s}$ scenarios $\theta^{(i)}$ sampled from
$\mathcal N(0,I_{n_\theta})$, with a penalty on the positive part of $G$ in
\eqref{eq:joint_excess},
\begin{equation}
  \min_{U\in\mathcal U}\;\max_{1\leq i\leq N_{\mathrm s}}
  \Big(J\big(U,\theta^{(i)}\big)
  +W_G\,\big(G(U,\theta^{(i)})\big)_+\Big),
  \label{eq:minmax_num}
\end{equation}
where $W_G>0$ is a given weight.
\end{itemize}
\LDTJ{}, \LDTI{}, CVaR, and Scenario-MinMax use the same objective $J$ in
\eqref{eq:objective}, the same three risks with the same thresholds $z_j$,
and the same uncertain inputs. \LDTJ{} and \LDTI{} constrain the probabilities
of the risks, whereas CVaR and Scenario-MinMax penalize the risks in the
objective.

\paragraph{Implementations}
\LDTJ{} and \LDTI{} use the orders of probability approximation $k_\rho=1$
(FORM) and $k_Q=k_v=2$ (SORM), since FORM provides a sufficiently accurate
estimate of the density-exceedance probability, and \LDTI{} uses the individual
risk thresholds $\alpha_j=\alpha/3$. \LDTJ{}, \LDTI{}, and CVaR estimate the
expected objective with the same $N=100$ samples.

All methods use the same
discretization of the coupled PDE--ODE model
\eqref{eq:coupled_dynamics}--\eqref{eq:ramp_queue}, an explicit finite volume
method with the Lax--Friedrichs flux and forward Euler time integration on $30$
cells and $300$ time steps, with $\Delta t=T/300$ and the Courant--Friedrichs--Lewy
number $0.5$. They also use the same smooth approximations of the maxima and
minima in the risk measures and the ramp discharge.\footnote{The suprema in \eqref{eq:density_risk}--\eqref{eq:speed_risk},
taken over the grid points of the monitoring windows, and the maximum over the
scenarios in \eqref{eq:minmax_num} are replaced by
$\smax_\mu(y_1,\dots,y_n)-\mu\log n$, where
$\smax_\mu(y_1,\dots,y_n):=\mu\log\sum_{i=1}^{n}e^{y_i/\mu}$ and $\mu=0.02$
($\mu=1.45\times10^{-3}$ for the queue risk). The maximum in
\eqref{eq:joint_excess} is replaced by $\smax_{0.037}$, the minimum
$\min\{a,b\}$ in \eqref{eq:ramp_discharge} by $-\smax_{1/412.7}(-a,-b)$, and the
positive part $(y)_+$ by $\smax_{0.02}(0,y)$.}
The methods are implemented in Python with JAX for reverse-mode automatic
differentiation. \LDTJ{} and \LDTI{} are solved by
\cref{alg:ldt_cc,alg:refine} with IPOPT and the MA57 linear solver
\cite{wachter2006implementation}. The Newton-type method in \cref{alg:ldt_cc} is a damped Broyden method
\cite{nocedal2006numerical} with a residual tolerance of $10^{-10}$.
\Cref{alg:refine} imposes the curvature condition \eqref{eq:order_condition}
with a margin of $10^{-3}$, that is, as
$\nu_j\max_{1\leq i\leq n_\theta-1}\kappa_{j,i}\leq1-10^{-3}$. CVaR is solved
with IPOPT in Setting~1 and with the limited-memory quasi-Newton method
L-BFGS-B \cite{byrd1995lbfgsb} in Setting~2, and Scenario-MinMax with L-BFGS-B.

\paragraph{Evaluation criteria}
The main criterion is the
violation probability of the returned control $U^\star$ for each risk and for
their union,
\begin{equation}
  P_j=\Prob\big(F_j(U^\star,\theta)\geq z_j\big),\quad j\in\mathcal J,
  \qquad
  P_\cup=\Prob\Big(\bigcup_{j\in\mathcal J}\{F_j(U^\star,\theta)\geq z_j\}\Big).
  \label{eq:violation_prob}
\end{equation}
We estimate each violation probability with
$10^6$ Monte Carlo samples of $\theta$, and a control satisfies the chance constraint
if the estimate of $P_\cup$ is at most $\alpha$. ALINEA is evaluated in closed loop, and
each realization of $\theta$ produces its own metering rate
through \eqref{eq:alinea}. We also report the mean speed,
the throughput, and the ramp delay,
\begin{equation}
  \begin{aligned}
  \text{mean speed}&=\frac{\E\big[\int_0^T\!\!\int_0^L(\rho_{\AV}u_{\AV}+\rho_{\HV}u_{\HV})\,\mathrm dx\,\mathrm dt\big]}
  {\E\big[\int_0^T\!\!\int_0^L\rho_{\tot}\,\mathrm dx\,\mathrm dt\big]},\\
  \text{throughput}&=\frac1{LT}\,\E\Big[\int_0^T\!\!\int_0^L(\rho_{\AV}u_{\AV}+\rho_{\HV}u_{\HV})\,\mathrm dx\,\mathrm dt\Big],\\
  \text{ramp delay}&=\E\Big[\int_0^TQ\,\mathrm dt\Big].
  \end{aligned}
  \label{eq:traffic_metrics}
\end{equation}
A larger mean speed, a larger throughput, and a
smaller ramp delay are better. They are estimated with an independent set of $10^4$ samples of $\theta$.

\subsection{Ramp metering in human-driven traffic}
\label{subsec:results_setting1}

In Setting~1, we aim to limit the three traffic risks by ramp metering alone, with $\beta=0$ and the risk thresholds $\alpha=0.2\%$, $0.5\%$, and $5\%$. We compare \LDTJ{} and \LDTI{} with CVaR for $\alpha=0.2\%$ and $0.5\%$ and with Scenario-MinMax for $\alpha=5\%$, and with ALINEA and the uncontrolled case $r\equiv1$ for all three risk thresholds.
Each method is solved with five random seeds, except for $\alpha=0.2\%$, and we report the seed with the union violation probability closest to $\alpha$.

\subsubsection{Comparison of traffic efficiency and chance constraint satisfaction}
\label{subsubsec:setting1_comparison}

To compare how the methods limit these three risks, we check whether each
method satisfies the chance constraint and we compare
the traffic efficiency of the resulting controls. \Cref{tab:setting1} lists the
violation probabilities \eqref{eq:violation_prob} of the three risks and of
their union, and the mean speed, the throughput, and the ramp delay
\eqref{eq:traffic_metrics}. As shown in \cref{tab:setting1}, the uncontrolled case violates the density
risk with probability $32.41\%$, far above all three risk thresholds, and ALINEA
violates the queue risk with probability $2.43\%$, above $\alpha=0.2\%$ and
$0.5\%$. In contrast, \LDTJ{} and \LDTI{} satisfy the chance constraint for
$\alpha=0.5\%$ and $5\%$ and come closest to $\alpha$ for $\alpha=0.2\%$, where no
method satisfies it. The mean speed, throughput and ramp delay are
also reported in the last columns. Since the metering rate is the only control,
they are nearly the same for all risk-aware methods.

\Cref{fig:setting1_riskdens} plots the probability density functions (PDFs) of
the three risks for $\alpha=0.5\%$. For every method, the speed difference risk
$F_v$ lies mostly far below $z_v$. The uncontrolled case strongly violates the
density threshold $z_\rho$, and the PDF of its density risk $F_\rho$ peaks at
$z_\rho$. This occurs because it admits every ramp vehicle without metering.
ALINEA bounds $F_\rho$ below $z_\rho$ but violates the queue threshold $z_Q$. The
reason here is different: ALINEA sets the metering rate by feedback and lets the
ramp queue grow until it reaches $z_Q$, so the PDF
of its queue risk $F_Q$ peaks just below $z_Q$. In contrast, \LDTJ{}, \LDTI{},
and CVaR shift the PDF of each risk far below its threshold.

\Cref{fig:setting1_rt} plots the metering rate $r(t)$ for $\alpha=0.5\%$ and
reports the total variation of $r(t)$ for each method. \LDTJ{} and \LDTI{} change
the metering rate gradually, with about half the total variation of CVaR and
ALINEA, whereas the metering rate of CVaR drops from $1$ to nearly $0$ within a
short interval and that of ALINEA switches between its lower bound $r_{\min}$
and $r=1$. A smooth metering rate is easier for the ramp meter to follow.
Thus, \LDTJ{} and \LDTI{} limit the risks as CVaR does but with a much
smoother metering rate.

Overall, in Setting~1, the risk-aware methods reach nearly the same mean speed
and throughput, and \LDTJ{} and \LDTI{} satisfy the chance constraint for
$\alpha=0.5\%$ and $5\%$, come closest to $\alpha$ for $\alpha=0.2\%$, and meter the ramp more smoothly than CVaR and ALINEA.

\begin{table}[!ht]
\centering
\caption{{Violation probabilities and traffic efficiency (Setting~1)}%
. \LDTI{} uses $\alpha_j=\alpha/3$, and \LDTJ{} and \LDTI{} use $k_\rho=1$ and $k_Q=k_v=2$. The uncontrolled case uses $r\equiv1$. The violation probabilities are estimated with $10^6$ samples of $\theta$ and the other metrics with $10^4$ samples. ALINEA is evaluated with $5\times10^4$ closed-loop samples. $\uparrow$ ($\downarrow$) marks a metric for which a larger (smaller) value is better. For each $\alpha$, bold marks the best value and underline the second best among the methods solved for this $\alpha$ that satisfy the chance constraint, and equal values share a mark.
In the $P_\cup$ column, the best value is the one closest to $\alpha$, and all methods solved for this $\alpha$ are compared.}

\label{tab:setting1}
\footnotesize
\setlength{\tabcolsep}{4pt}
\begin{tabular}{@{}lcccccccc@{}}
\toprule
Method & {$\alpha$} & $P_\rho$ & $P_Q$ & $P_v$ & $P_\cup$ & Mean & Throughput & Ramp \\
 & {(\%)} & (\%) & (\%) & (\%) & (\%) & speed~$\uparrow$ & $\uparrow$ & delay~$\downarrow$ \\
\midrule
{\LDTJ{}} & {0.2} & {0.082} & {0.105} & {0.061} & {\textbf{0.248}} & {0.564} & {0.2359} & {0.0891} \\ 
{\LDTI{}} & {0.2} & {0.070} & {0.104} & {0.089} & {\underline{0.263}} & {0.566} & {0.2359} & {0.0947} \\
{CVaR} & {0.2} & {0.071} & {0.138} & {0.127} & {0.335} & {0.568} & {0.2358} & {0.1075} \\
\midrule {\LDTJ{}} & {0.5} & {0.060} & {0.231} & {0.061} & {0.352} & {\underline{0.569}} & {\underline{0.2357}} & {\underline{0.1122}} \\
{\LDTI{}} & {0.5} & {0.024} & {0.315} & {0.093} & {\underline{0.431}} & {\textbf{0.570}} & {\underline{0.2357}} & {0.1164} \\
{CVaR} & {0.5} & {0.328} & {0.035} & {0.128} & {\textbf{0.489}} & {0.564} & {\textbf{0.2359}} & {\textbf{0.0906}} \\

\midrule {\LDTJ{}} & {5} & {1.995} & {0.015} & {0.374} & {\underline{2.384}} & {\underline{0.565}} & {\underline{0.2356}} & {\underline{0.0971}} \\
{\LDTI{}} & {5} & {0.597} & {0.071} & {0.635} & {1.300} & {\textbf{0.569}} & {0.2354} & {0.1145} \\
{Scenario-MinMax} & {5} & {3.686} & {0.001} & {0.054} & {\textbf{3.741}} & {0.555} & {\textbf{0.2361}} & {\textbf{0.0450}} \\
\midrule {ALINEA} & {N/A} & {0.002} & {2.434} & {0.016} & {2.450} & {0.573} & {0.2361} & {0.1209} \\
{Uncontrolled case} & {N/A} & {32.41} & {0.000} & {0.006} & {32.41} & {0.544} & {0.2355} & {0.0033} \\
\bottomrule
\end{tabular}
\end{table}

\begin{figure}[!ht]
\centering
\includegraphics[width=\linewidth]{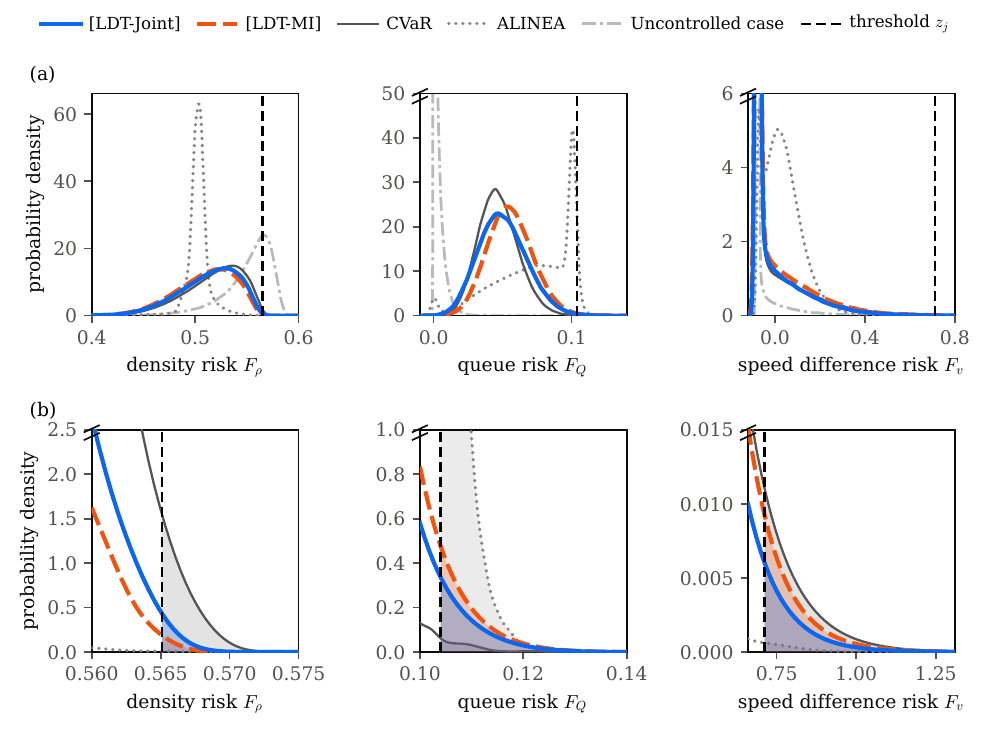}
\caption{Probability density functions of the density risk $F_\rho$, the
queue risk $F_Q$, and the speed difference risk $F_v$ in Setting~1 for
$\alpha=0.5\%$, (a) over the range of most samples and (b) near the thresholds for
\LDTJ{}, \LDTI{}, CVaR, and ALINEA. Two slashes on a vertical axis mark a truncated axis.
}
\label{fig:setting1_riskdens}
\end{figure}

\begin{figure}[!ht]
\centering
\includegraphics[width=0.92\linewidth]{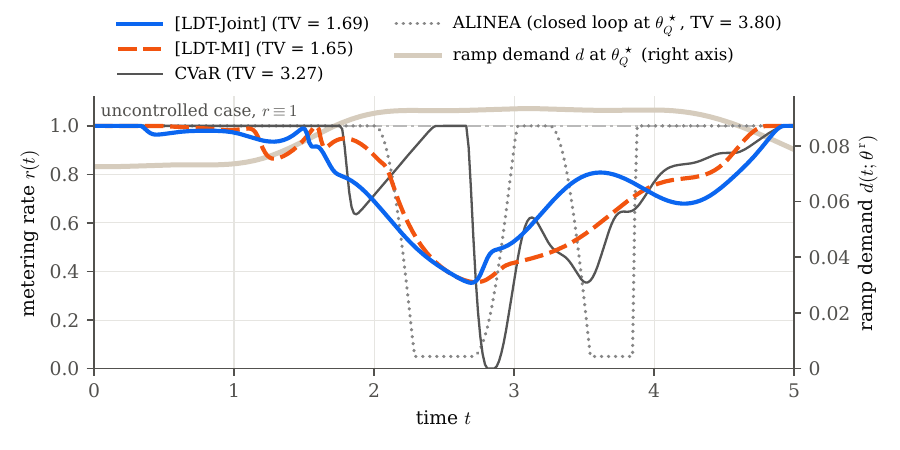}
\caption{Metering rate $r(t)$ in Setting~1 for $\alpha=0.5\%$. The controls
of \LDTJ{}, \LDTI{}, and CVaR, and ALINEA in closed loop for
$\theta=\theta_Q^\star$, the LDT optimizer of the queue risk for the control of
\LDTJ{}. The controls are those of \cref{tab:setting1}, and the dash-dotted line
marks the uncontrolled case, $r\equiv1$. The light solid line (right axis) is the ramp demand $d(t;\theta^{\ramp})$ for $\theta=\theta_Q^\star$. In the legend, TV is the total variation $\sum_k|r(t_{k+1})-r(t_k)|$ of each metering rate.
}
\label{fig:setting1_rt}
\end{figure}

\subsubsection{Sensitivity to the random seed}
\label{subsubsec:setting1_seeds}

A risk-aware method should satisfy the chance constraint in different random realizations. To assess the robustness of the four risk-aware methods for $\alpha=0.5\%$ and $5\%$, we evaluate each method over five random seeds. \Cref{tab:setting1_seeds}
reports the mean of each metric over the seeds and the number of seeds that
satisfy the chance constraint, and \cref{fig:setting1_robustness} plots $P_\cup/\alpha$ for
each seed.

\begin{table}[!ht]
\centering
\caption{Mean violation probabilities and traffic efficiency over the five seeds (Setting~1). The settings, the sample sizes, and the arrows are as in \cref{tab:setting1}.}
\label{tab:setting1_seeds}
\footnotesize
\setlength{\tabcolsep}{3.5pt}
\begin{tabular}{@{}lccccccccc@{}}
\toprule
Method & $\alpha$ & $P_\rho$ & $P_Q$ & $P_v$ & $P_\cup$ & $P_\cup$ & Mean & Throughput & Ramp \\
 & (\%) & (\%) & (\%) & (\%) & (\%) & $\leq\alpha$ & speed~$\uparrow$ & $\uparrow$ & delay~$\downarrow$ \\
\midrule
\LDTJ{} & 0.5 & 0.064 & 0.195 & 0.054 & 0.313 & 5/5 & 0.568 & 0.2358 & 0.1058 \\
\LDTI{} & 0.5 & 0.024 & 0.292 & 0.066 & 0.382 & 5/5 & 0.569 & 0.2358 & 0.1096 \\
CVaR & 0.5 & 0.316 & 0.145 & 0.181 & 0.641 & 3/5 & 0.567 & 0.2358 & 0.1017 \\
\midrule
\LDTJ{} & 5 & 2.038 & 0.010 & 0.156 & 2.202 & 5/5 & 0.563 & 0.2357 & 0.0889 \\
\LDTI{} & 5 & 0.587 & 0.052 & 0.362 & 0.999 & 5/5 & 0.568 & 0.2356 & 0.1083 \\
Scenario-MinMax & 5 & 2.644 & 0.015 & 0.031 & 2.690 & 4/5 & 0.557 & 0.2359 & 0.0603 \\
\bottomrule
\end{tabular}
\end{table}

\begin{figure}[!ht]
\centering
\includegraphics[width=0.92\linewidth]{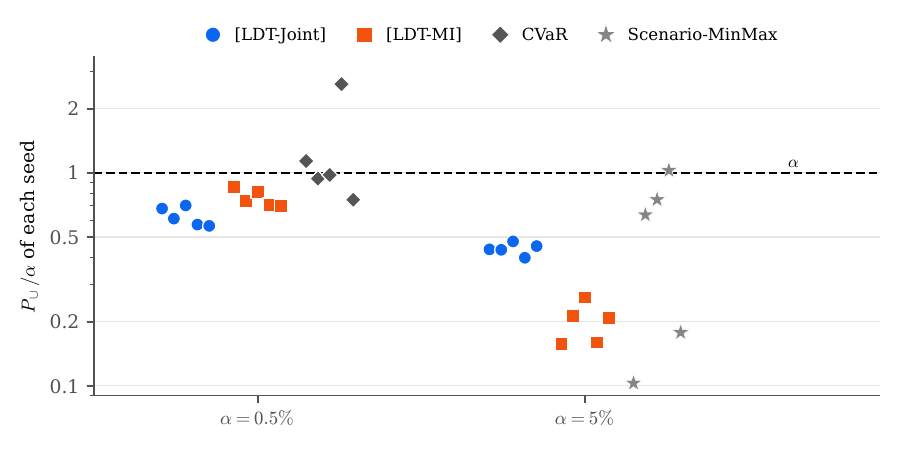}
\caption{Union violation probability relative to the risk threshold,
$P_\cup/\alpha$, for the five seeds in Setting~1 for $\alpha=0.5\%$ and
$5\%$. Each marker is the control of one seed, and the dashed line marks
$\alpha$.
Each $P_\cup$ is estimated with $10^6$ samples of $\theta$.}
\label{fig:setting1_robustness}
\end{figure}

As shown in \cref{tab:setting1_seeds}, \LDTJ{} and \LDTI{} satisfy the chance
constraint on every seed for both risk thresholds, and
\cref{fig:setting1_robustness} shows that their union violation probabilities
change little across the seeds. In contrast, CVaR violates the chance constraint
on two of the five seeds for $\alpha=0.5\%$, and Scenario-MinMax on one of the
five seeds for $\alpha=5\%$, and the union violation probabilities of both
methods spread over a wide range. This occurs because \LDTJ{} and \LDTI{} impose
$\alpha$ directly through their chance constraints, whereas CVaR and
Scenario-MinMax control the violation probability only indirectly through their
weights and depend on the sampled CVaR term and scenarios, which change with the
seed.

\LDTJ{} and \LDTI{} differ in how they allocate $\alpha$ among the risks.
\LDTI{} assigns $\alpha/3$ to each risk, whereas \LDTJ{} optimizes the allocation
weights $\omega$ together with the control. For $\alpha=0.5\%$, both methods place
most of their violation probability on the queue risk, and their union violation
probabilities are close. For $\alpha=5\%$, \LDTJ{} comes closer to $\alpha$ than
\LDTI{} on every seed, with a mean ramp delay about $18\%$ smaller. This occurs
because the queue and speed difference risks need only a small part of $\alpha$,
and \LDTJ{} assigns the rest to the density risk, which allows it to meter the
ramp less.

Overall, \LDTJ{} and \LDTI{} satisfy the chance constraint on every seed for
$\alpha=0.5\%$ and $5\%$, with little change in the union violation probability
across the seeds, and, for $\alpha=5\%$, \LDTJ{} comes closer to $\alpha$ than
\LDTI{} and reduces the mean ramp delay by optimizing the allocation of
$\alpha$. 
This is because they replace the probabilities in the constraints with deterministic approximations, so randomness arises only when evaluating the sample average of the objective, which provides a relatively robust estimate of the mean behavior with a moderate number of samples.

\subsection{Ramp metering and AV velocity control in mixed traffic}
\label{subsec:results_setting2}

In Setting~2, the traffic is mixed, and we control both the metering rate $r(t)$ and the AV velocity field $u_{\AV}(x,t)$ to limit the same three risks. 
The speed bounds are $u_{\AV}^{\min}=0.7$ and
$u_{\AV}^{\max}=0.8$. We use the risk threshold $\alpha=0.5\%$.
The AV penetration rate is $\beta=0.29$.
As in Setting~1 for $\alpha=0.5\%$, we compare \LDTJ{} and \LDTI{} with
CVaR. 
ALINEA and the
uncontrolled case $r\equiv1$ serve as references, and both hold the AV
velocity at $u_{\AV}\equiv0.75$, the midpoint of the speed bounds.

\subsubsection{Comparison of traffic efficiency and chance constraint satisfaction}
\label{subsubsec:setting2_comparison}

To compare how the methods limit the three risks when the AV velocity field
is a second control, we again check whether each method satisfies the chance
constraint, and we compare the traffic efficiency of the resulting controls.
\Cref{tab:setting2} lists the same quantities as \cref{tab:setting1}.
\Cref{tab:setting2} shows that \LDTJ{} and \LDTI{} satisfy the chance
constraint, as CVaR does, and \LDTJ{} comes closest to $\alpha$. In contrast,
the uncontrolled case violates the density risk with probability $10.66\%$, far
above $\alpha$, and ALINEA exceeds $\alpha$, mostly on the queue risk.

\begin{table}[!ht]
\centering
\caption{Violation probabilities and traffic efficiency (Setting~2, $\beta=0.29$, $\alpha=0.5\%$)%
. ALINEA and the uncontrolled case use $u_{\AV}\equiv0.75$, and ALINEA is evaluated with $10^5$ closed-loop samples. The other settings and the marks are as in \cref{tab:setting1}.}
\label{tab:setting2}
\footnotesize
\setlength{\tabcolsep}{4pt}
\begin{tabular}{@{}lccccccc@{}}
\toprule
Method & $P_\rho$ & $P_Q$ & $P_v$ & $P_\cup$ & Mean & Throughput & Ramp \\
 & (\%) & (\%) & (\%) & (\%) & speed~$\uparrow$ & $\uparrow$ & delay~$\downarrow$ \\
\midrule
\LDTJ{} & 0.306 & 0.000 & 0.079 & \textbf{0.386} & 0.629 & \textbf{0.2543} & \textbf{0.0456} \\
\LDTI{} & 0.113 & 0.001 & 0.100 & \underline{0.214} & \underline{0.632} & \underline{0.2494} & \underline{0.0657} \\
CVaR & 0.000 & 0.074 & 0.057 & 0.132 & \textbf{0.648} & 0.2464 & 0.1033 \\
\midrule
ALINEA & 0.017 & 2.435 & 0.008 & 2.449 & 0.640 & 0.2483 & 0.1414 \\
Uncontrolled case & 10.66 & 0.000 & 0.143 & 10.80 & 0.615 & 0.2530 & 0.0033 \\
\bottomrule
\end{tabular}
\end{table}

Unlike in Setting~1, where the metering rate is the only control, the
throughput differs between the methods, and \LDTJ{} and \LDTI{} reach a higher
throughput and a smaller ramp delay than CVaR and ALINEA. \LDTJ{} reaches the
highest throughput in \cref{tab:setting2}, above that of the uncontrolled case,
and its ramp delay is less than half of that of CVaR. The mean speeds of
\LDTJ{} and \LDTI{} are below those of CVaR and ALINEA. This occurs
because CVaR and ALINEA hold more vehicles in the ramp queue and fewer vehicles
on the mainline, which raises their mean speed and lowers their throughput.

\Cref{fig:setting2_riskdens} plots the PDFs of the three risks for
$\beta=0.29$. \LDTJ{} keeps $F_\rho$ closest to $z_\rho$ and $F_Q$ closest to
zero, whereas CVaR moves $F_\rho$ furthest below $z_\rho$ and builds the longest
ramp queue of the three controls. As a result, \LDTJ{} admits more ramp vehicles to the mainline than CVaR
and keeps a shorter ramp queue, so it reaches a higher throughput and a
smaller ramp delay.

\begin{figure}[!ht]
\centering
\includegraphics[width=\linewidth]{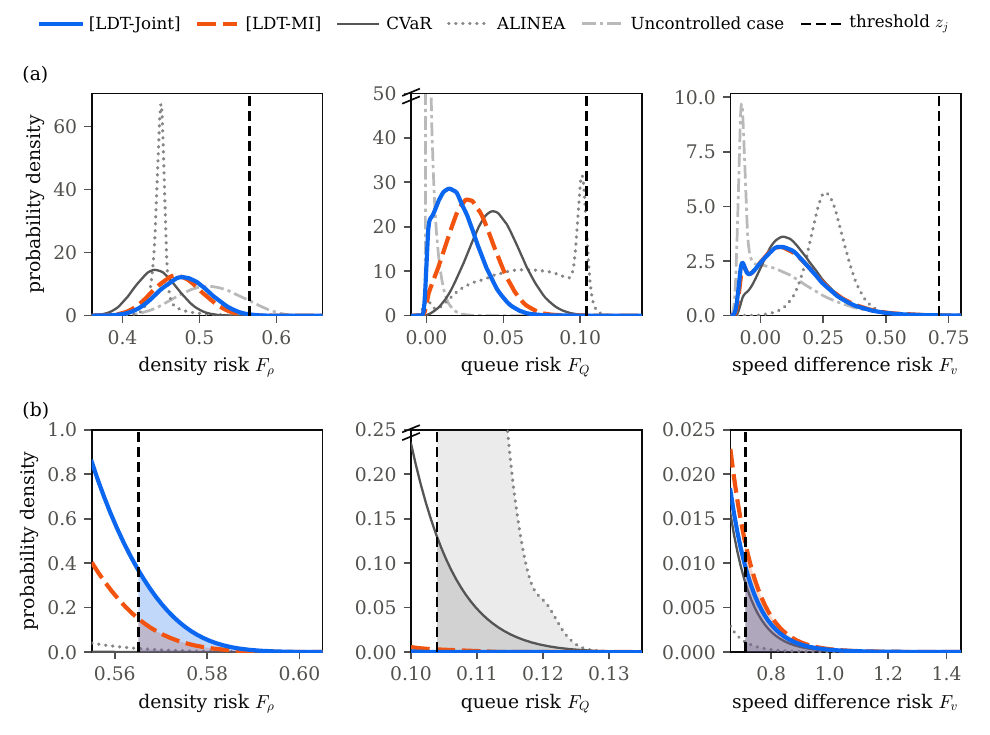}
\caption{Probability density functions of the density risk $F_\rho$, the
queue risk $F_Q$, and the speed difference risk $F_v$ in Setting~2 for
$\alpha=0.5\%$ and $\beta=0.29$, (a) over the range of most samples and (b) near the thresholds for
\LDTJ{}, \LDTI{}, CVaR, and ALINEA. Two slashes on a vertical axis mark a truncated axis.}
\label{fig:setting2_riskdens}
\end{figure}

\begin{figure}[!ht]
\centering
\includegraphics[width=0.92\linewidth]{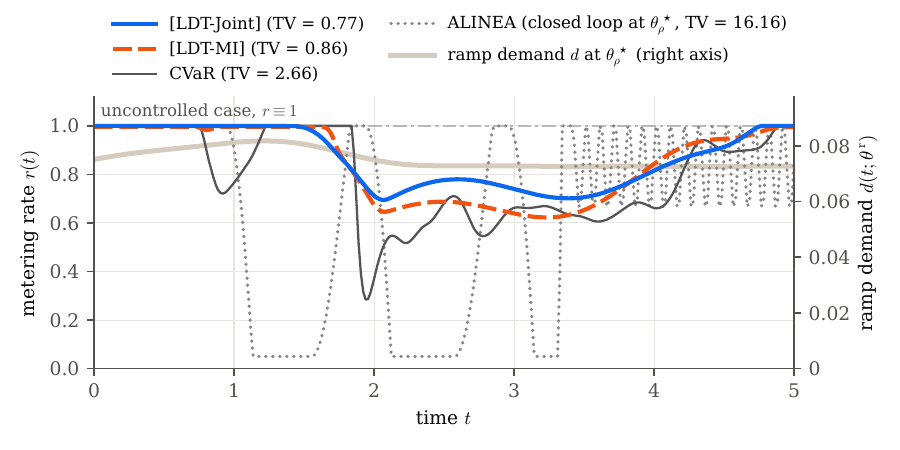}
\caption{Metering rate $r(t)$ in Setting~2 for $\alpha=0.5\%$ and
$\beta=0.29$. The controls of \LDTJ{}, \LDTI{}, and
CVaR, and ALINEA in closed loop for $\theta=\theta_\rho^\star$, the LDT
optimizer of the density risk for the control of \LDTJ{}. The controls are
those of \cref{tab:setting2}, and the dash-dotted line marks the uncontrolled
case, $r\equiv1$. The light solid line (right axis) is the ramp demand $d(t;\theta^{\ramp})$ for $\theta=\theta_\rho^\star$. In the legend, TV is the total variation $\sum_k|r(t_{k+1})-r(t_k)|$ of each metering rate.
}
\label{fig:setting2_rt}
\end{figure}

\Cref{fig:setting2_rt} plots the metering rate $r(t)$ for $\beta=0.29$.
\LDTJ{} and \LDTI{} lower the metering rate only to about $0.7$ and
$0.6$ and change it gradually, with less than a third of the total variation of
CVaR. In contrast, CVaR lowers $r$ to about $0.3$ near $t=2$, and ALINEA, which
controls only the metering rate, switches between $r_{\min}$ and $r=1$ and then
oscillates between about $0.7$ and $1$. ALINEA oscillates because its
ramp queue reaches $z_Q$ and the queue override \eqref{eq:alinea_queue} corrects
the queue one time step late. In mixed traffic, where the AV velocity field is a
second control, \LDTJ{} and \LDTI{} meter the ramp less than in Setting~1 and
change the metering rate less, with about half the total variation.

\begin{figure}[!ht]
\centering
\includegraphics[width=\linewidth]{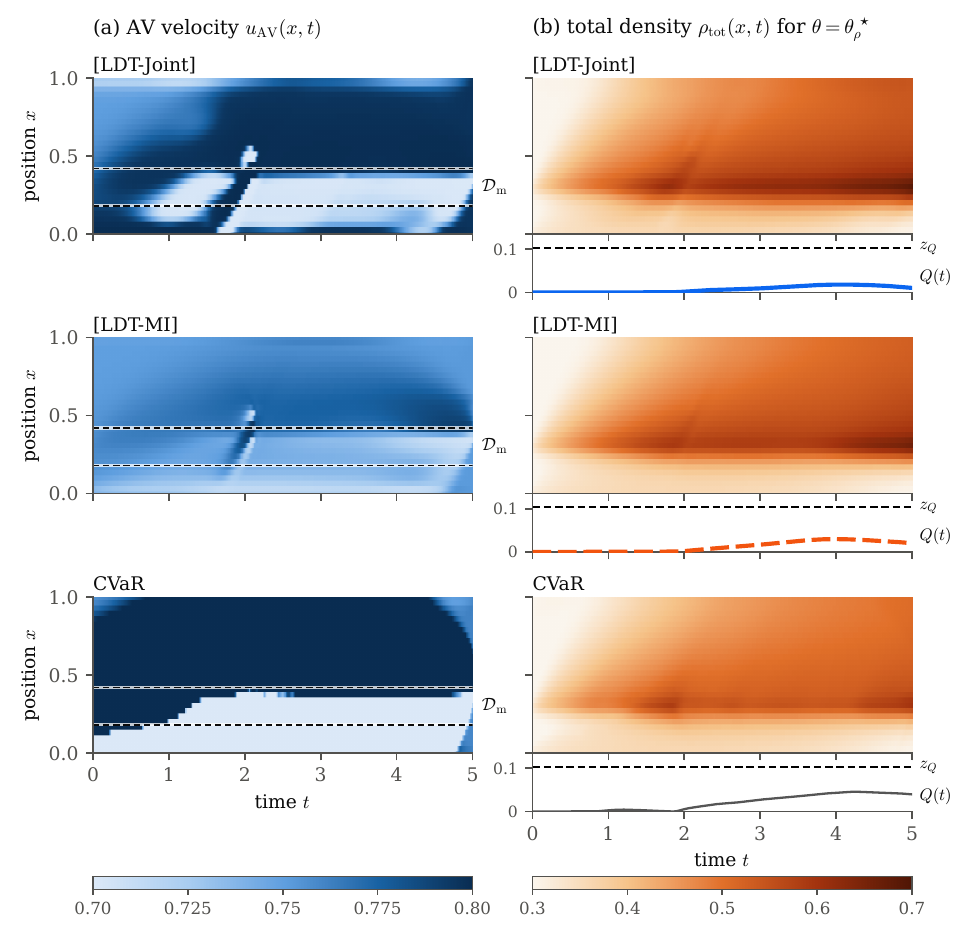}
\caption{(a) Optimal AV velocity $u_{\AV}(x,t)$ and (b) total density $\rho_{\tot}(x,t)$ of
\LDTJ{} (top), \LDTI{} (middle), and CVaR (bottom) in Setting~2 for $\alpha=0.5\%$
and $\beta=0.29$. Below each density map, (b) shows the ramp queue length $Q(t)$ of the same control. The density and the queue length are computed for $\theta=\theta_\rho^\star$, the LDT
optimizer of the density risk for the control of \LDTJ{}. The dashed lines mark the
merge region $\mathcal D_{\mathrm m}$ in (a) and the threshold $z_Q$ in (b).}
\label{fig:setting2_uav}
\end{figure}

\Cref{fig:setting2_uav} plots the AV velocity profiles of the three
controls and, for $\theta=\theta_\rho^\star$, their total density
and ramp queue. \LDTJ{} concentrates AV speed reductions in and
immediately upstream of the merge region after $t=2$, while
maintaining higher speeds downstream. \LDTI{} uses more moderate
speed adjustments, whereas CVaR maintains a broader low-speed
region upstream and has a longer ramp queue.
Thus, \LDTJ{} and \LDTI{} achieve higher throughput and lower
ramp delay than CVaR, with less extensive AV speed reductions.

Overall, for $\beta=0.29$, \LDTJ{} and \LDTI{} satisfy the chance
constraint with higher throughput, lower ramp delay, and smoother
ramp metering than CVaR and ALINEA. They also use less extensive
AV speed reductions than CVaR.

\subsubsection{Sensitivity to the AV penetration rate}
\label{subsubsec:setting2_penetration}

The AV penetration rate varies across road settings, and therefore so does the control authority of the AV velocity field. To investigate the performance and robustness of each method for different penetration rates, we also solve Setting~2 with $\beta=0.15$ (smaller AV penetration rate) while keeping all other parameters unchanged. 
\Cref{tab:setting2_penetration}
compares the controls for the two penetration rates, and
\cref{fig:setting2_penetration} plots $P_\cup/\alpha$ and the ramp delay
against $\beta$, including $\beta=0$ from Setting~1.

\begin{table}[!ht]
\centering
\caption{Violation probabilities and traffic efficiency for two AV penetration rates (Setting~2, $\alpha=0.5\%$). The settings are as in \cref{tab:setting2}, and the marks are as in \cref{tab:setting1}, for each $\beta$.}
\label{tab:setting2_penetration}
\footnotesize
\setlength{\tabcolsep}{4pt}
\begin{tabular}{@{}lcccccccc@{}}
\toprule
Method & $\beta$ & $P_\rho$ & $P_Q$ & $P_v$ & $P_\cup$ & Mean & Throughput & Ramp \\
 & & (\%) & (\%) & (\%) & (\%) & speed~$\uparrow$ & $\uparrow$ & delay~$\downarrow$ \\
\midrule
\LDTJ{} & 0.15 & 0.235 & 0.016 & 0.128 & \underline{0.379} & 0.607 & \textbf{0.2429} & \textbf{0.0949} \\
\LDTJ{} & 0.29 & 0.306 & 0.000 & 0.079 & \textbf{0.386} & 0.629 & \textbf{0.2543} & \textbf{0.0456} \\
\LDTI{} & 0.15 & 0.062 & 0.127 & 0.212 & \textbf{0.401} & \underline{0.609} & \underline{0.2423} & 0.1127 \\
\LDTI{} & 0.29 & 0.113 & 0.001 & 0.100 & \underline{0.214} & \underline{0.632} & \underline{0.2494} & \underline{0.0657} \\
CVaR & 0.15 & 0.018 & 0.127 & 0.138 & 0.282 & \textbf{0.612} & 0.2422 & \underline{0.1111} \\
CVaR & 0.29 & 0.000 & 0.074 & 0.057 & 0.132 & \textbf{0.648} & 0.2464 & 0.1033 \\
\midrule
Uncontrolled case & 0.15 & 28.80 & 0.000 & 0.042 & 28.84 & 0.579 & 0.2455 & 0.0033 \\
Uncontrolled case & 0.29 & 10.66 & 0.000 & 0.143 & 10.80 & 0.615 & 0.2530 & 0.0033 \\
\bottomrule
\end{tabular}
\end{table}

\begin{figure}[!ht]
\centering
\includegraphics[width=\linewidth]{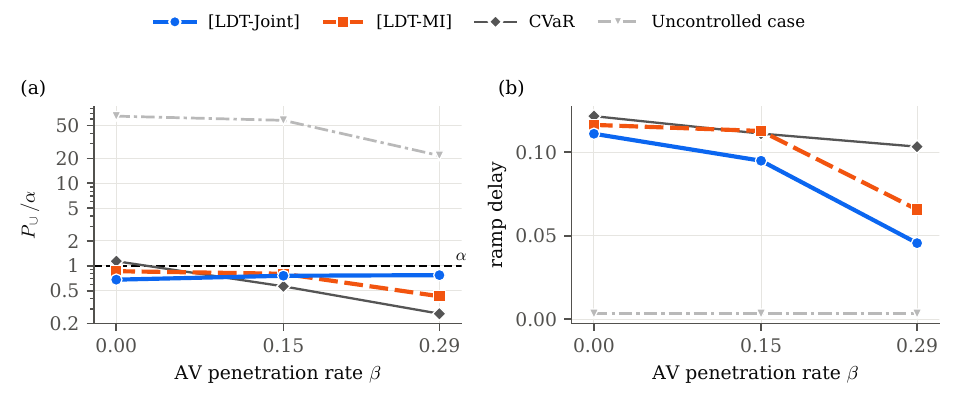}
\caption{(a) Union violation probability relative to the risk threshold,
$P_\cup/\alpha$, and (b) ramp delay for different AV penetration rates
$\beta$, with $\alpha=0.5\%$. The values for $\beta=0.15$ and $0.29$ are
those of \cref{tab:setting2_penetration}. For $\beta=0$, the traffic is
human-driven, and the values are those of the Setting~1 controls with the
same seeds as the Setting~2 controls.}
\label{fig:setting2_penetration}
\end{figure}

As shown in \cref{tab:setting2_penetration} and \cref{fig:setting2_penetration}, \LDTJ{} and \LDTI{} satisfy the chance constraint for both penetration rates, as CVaR does, whereas the uncontrolled case violates it. For $\beta=0.15$, \LDTJ{} and \LDTI{} come closer to $\alpha$ than CVaR, and \LDTJ{} reaches the highest throughput and the smallest ramp delay of the three controls. For $\beta=0.29$, \LDTJ{} keeps nearly the same union violation
probability, whereas those of \LDTI{} and CVaR fall further below $\alpha$.
Thus, \LDTJ{} again reaches the highest throughput and the smallest ramp delay,
and the lower union violation probabilities of \LDTI{} and CVaR come at the
cost of a lower traffic efficiency.

As $\beta$ increases from $0.15$ to $0.29$, ramp delay decreases
by about $50\%$ for \LDTJ{}, compared with about $40\%$ for
\LDTI{} and less than $10\%$ for CVaR. Throughput also increases
for all three methods. Although CVaR achieves the highest mean
speed at both penetration rates, it has lower throughput and
higher ramp delay than \LDTJ{}.

Overall, as $\beta$ increases from $0.15$ to $0.29$,
\LDTJ{} performs most robustly, maintaining nearly the same union violation probability
and achieving a greater reduction in ramp delay than \LDTI{}
and CVaR.

\endgroup\section{Conclusion and discussion}
\label{sec:conclusion}

In this paper, we developed a sampling-free, rare chance-constrained optimal control framework for freeway traffic management.
The framework limits the probabilities of the density, queue, and speed difference risks through either one joint chance constraint or multiple individual chance constraints.
By combining the coupled PDE--ODE model with LDT, FORM, and SORM, we converted these challenging chance-constrained stochastic problems into tractable deterministic NLPs, \LDTJ{} for the joint chance constraint and \LDTI{} for the individual chance constraints.
The size of both NLPs is independent of the risk threshold.
We also established sufficient conditions, one set for the FORM approximations and one for the SORM approximations, under which a feasible point of \LDTJ{} or \LDTI{} is feasible for the original chance-constrained problem.

We tested the framework on ramp metering in human-driven traffic and on joint ramp metering and AV velocity control in mixed traffic.
In human-driven traffic, \LDTJ{} and \LDTI{} satisfy the chance constraint for the risk thresholds $0.5\%$ and $5\%$ on every random seed without tuning any weight, whereas the violation probabilities of CVaR and Scenario-MinMax change with the seed and exceed the risk threshold on some seeds.
In mixed traffic, \LDTJ{} and \LDTI{} reach a higher throughput with a smaller ramp delay than CVaR and ALINEA, and their advantage in ramp delay over CVaR grows with the AV penetration rate.
\LDTJ{} determines the individual risk thresholds within the optimization and reaches a smaller ramp delay than \LDTI{} in both settings.

Future work includes extensions to freeway stretches with multiple on ramps and off ramps, and to non-Gaussian random parameters.

\section*{Acknowledgments}
This work was supported by NSF under Grant DMS-2529292.

\appendix
\section{Proofs of the results in \texorpdfstring{\cref{subsec:theoretical_analysis}}{Section 5.2}}
\label{app:proofs}

\begin{proof}[Proof of \cref{thm:form_feasibility}]
As in
\cite[Proposition~3.1]{tong2022rare}, \eqref{eq:tangent_dominance} gives
$\Prob(F_j(U,\theta)\geq z_j)\leq\Prob(\theta\in\mathcal H_j)
=\Phi(-\|\theta_j^\star\|_2)=\widehat P_1(U,\theta_j^\star)$. Since
$\theta_j^\star$ also lies in the rare event set by \eqref{eq:nlpr_limit} or
\eqref{eq:nlpi_phys} and is the unique point of $\mathcal H_j$ closest to
the origin, it is the unique LDT optimizer of risk $j$.
\end{proof}

\begin{proof}[Proof of \cref{thm:sorm_feasibility}]
Fix $j$ and suppress the index. As in the proof of \cref{thm:form_feasibility},
$\theta^\star\neq0$, $\nu>0$, and
$\nabla_\theta F(U,\theta^\star)=\theta^\star/\nu$. Let
$\eta=\|\theta^\star\|_2$ and $\hat n=\theta^\star/\eta$, and write
$\theta=\theta_\parallel\hat n+\theta_\perp$ with $\theta_\perp\perp\hat n$; then
$\theta_\parallel$ and $\theta_\perp$ are independent and standard normal on $\R$
and on the tangent plane. Since $F(U,\theta^\star)=z$ and
$H_{\mathrm{LDT}}\hat n=0$, \eqref{eq:parabolic_model} gives
\begin{equation*}
  \big\{\theta:\widetilde{\mathcal T}(U,\theta;\theta^\star)\geq z\big\}
  =\big\{\theta:\theta_\parallel\geq\eta-q(\theta_\perp)\big\},\qquad
  q(\theta_\perp):=\tfrac{\nu}{2\eta}\,\theta_\perp^{\top}H_{\mathrm{LDT}}\,\theta_\perp.
\end{equation*}
The first inequality of \eqref{eq:sorm_marginal_bound} follows from
\eqref{eq:parabolic_dominance}. For the second, the substitution $t=\eta+s$ in
$\Phi(-\eta+q)=(2\pi)^{-1/2}\int_{\eta-q}^{\infty}e^{-t^2/2}\,\mathrm dt$ and
$e^{-s^2/2}\leq1$ give, for every $q\in\R$, the Gaussian tail bound
\begin{align*}
  \Phi(-\eta+q)
  &=\frac{e^{-\eta^2/2}}{\sqrt{2\pi}}\int_{-q}^{\infty}e^{-\eta s-s^2/2}\,\mathrm ds\\
  &\leq\frac{e^{-\eta^2/2}}{\sqrt{2\pi}}\int_{-q}^{\infty}e^{-\eta s}\,\mathrm ds
  =(2\pi\eta^2)^{-1/2}e^{-\eta^2/2}e^{\eta q}.
\end{align*}
Applying this bound with $q=q(\theta_\perp)$ and integrating over $\theta_\perp$
as in the proof of \cite[Lemma~4.1]{tong2021extreme} gives
$\Prob(\widetilde{\mathcal T}(U,\theta;\theta^\star)\geq z)\leq\widehat P_2(U,\theta^\star)$,
where the Gaussian integral over $\theta_\perp$ is finite by
\eqref{eq:order_condition}. Finally, by the curvature condition
\eqref{eq:order_condition}, the paraboloid $\theta_\parallel=\eta-q(\theta_\perp)$
has a smaller curvature than the sphere $\{\theta:\|\theta\|_2=\eta\}$ in every
tangent direction. By \eqref{eq:parabolic_dominance}, the rare event set
therefore lies outside this sphere except at $\theta^\star$, so $\theta^\star$ is
the unique LDT optimizer of the risk.
\end{proof}

\begin{proof}[Proof of \cref{cor:feasibility}]
By \cref{thm:form_feasibility,thm:sorm_feasibility},
$\Prob(F_j(U,\theta)\geq z_j)\leq\widehat P_{k_j}(U,\theta_j^\star)$ for every
$j\in\mathcal J$. For \LDTJ{}, \eqref{eq:nlpr_prob} and
\eqref{eq:nlpr_alloc} imply
$\sum_{j\in\mathcal J}\widehat P_{k_j}(U,\theta_j^\star)\leq\sum_{j\in\mathcal J}\alpha\omega_j=\alpha$,
and the joint chance constraint of \eqref{eq:general_cc} follows from the union
bound as in \eqref{eq:traffic_union_bound}. For \LDTI{},
\eqref{eq:nlpi_prob} implies $\widehat P_{k_j}(U,\theta_j^\star)\leq\alpha_j$, and
the chance constraints of \eqref{eq:general_cc_individual} follow.
\end{proof}

\begin{proof}[Proof of \cref{thm:single_level}]

\emph{Proof of (a).} Fix $j$. Since $\nabla_\theta F_j(U,\theta_j^\star(U,z_j))\neq0$,
the LDT optimizer satisfies the KKT conditions of the LDT optimization problem.
As in the proof of \cref{thm:form_feasibility}, constraint
\eqref{eq:bilevel_prob} shows that the LDT optimizer is nonzero, so its
Lagrange multiplier $\nu_j$ is positive and the constraint is active. Hence
\eqref{eq:nlpr_limit} and \eqref{eq:nlpr_stat} hold, and the other constraints
of \LDTJ{} are those of \eqref{eq:bilevel_split}.

\emph{Proof of (b).} By \cref{thm:form_feasibility} when $k_j=1$ and by
\cref{thm:sorm_feasibility} when $k_j=2$, $\theta_j^\star$ is the unique LDT
optimizer $\theta_j^\star(U,z_j)$ of risk $j$. Hence \eqref{eq:bilevel_lower}
holds, and the other constraints of \eqref{eq:bilevel_split} are those of
\LDTJ{}.

\emph{Proof of (c).} Both problems minimize the same sample-average objective
$\frac1N\sum_{i=1}^NJ(U,\theta^{(i)})$, which depends only on $U$. Suppose that
$(\bar U,\bar\omega,\allowbreak\{\bar\theta_j,\bar\nu_j\}_{j\in\mathcal J})$ is a
local solution of \LDTJ{}. By (b), $(\bar U,\bar\omega)$ is feasible for
\eqref{eq:bilevel_split}. By (a) and because $F_j$ is twice continuously
differentiable in $(U,\theta)$, every feasible point $(U,\omega)$ of
\eqref{eq:bilevel_split} near $(\bar U,\bar\omega)$ gives a feasible point
$(U,\omega,\allowbreak\{\theta_j^\star(U,z_j),\nu_j\}_{j\in\mathcal J})$ of
\LDTJ{} near
$(\bar U,\bar\omega,\allowbreak\{\bar\theta_j,\bar\nu_j\}_{j\in\mathcal J})$ with
the same objective value. Since
$(\bar U,\bar\omega,\allowbreak\{\bar\theta_j,\bar\nu_j\}_{j\in\mathcal J})$ is a
local solution of \LDTJ{}, this value is not smaller than that at
$(\bar U,\bar\omega)$. Thus $(\bar U,\bar\omega)$ is a local solution of
\eqref{eq:bilevel_split}.

Conversely, suppose that $(\bar U,\bar\omega)$ is a local solution of
\eqref{eq:bilevel_split} and that every feasible point of \LDTJ{} in a
neighborhood of
$(\bar U,\bar\omega,\allowbreak\{\bar\theta_j,\bar\nu_j\}_{j\in\mathcal J})$
satisfies the conditions of (b). By (b), the components $(U,\omega)$ of each such
point form a feasible point of \eqref{eq:bilevel_split} near $(\bar U,\bar\omega)$
with the same objective value. Since $(\bar U,\bar\omega)$ is a local solution of
\eqref{eq:bilevel_split}, this value is not smaller than that at
$(\bar U,\bar\omega)$. Thus
$(\bar U,\bar\omega,\allowbreak\{\bar\theta_j,\bar\nu_j\}_{j\in\mathcal J})$ is a
local solution of \LDTJ{}.

For \LDTI{}, the same argument applies with the weights fixed at
$\omega_j=\alpha_j/\alpha$.
\end{proof}

\begin{proof}[Proof of \cref{cor:log_asymptotics}]
Write $\eta=\|\theta_j^\star\|_2$ and $P=\Prob(F_j(U,\theta)\geq z_j)$. By
\cref{thm:form_feasibility} when $k_j=1$ and by \cref{thm:sorm_feasibility} when $k_j=2$,
$P\leq\widehat P_{k_j}(U,\theta_j^\star)$. By \eqref{eq:form_sorm_prob_form} and the
bound (2-10) in \cite{tong2021extreme},
$\widehat P_1(U,\theta_j^\star)=\Phi(-\eta)\leq(2\pi\eta^2)^{-1/2}e^{-\eta^2/2}$.
By \eqref{eq:form_sorm_prob_sorm},
$\widehat P_2(U,\theta_j^\star)=(2\pi\eta^2)^{-1/2}e^{-\eta^2/2}
\prod_{i=1}^{n_\theta-1}(1-\nu_j\kappa_{j,i})^{-1/2}$, and every factor
$1-\nu_j\kappa_{j,i}$ is at least $\delta$. Hence
$\widehat P_2(U,\theta_j^\star)\leq\delta^{-(n_\theta-1)/2}(2\pi\eta^2)^{-1/2}e^{-\eta^2/2}$.

For the lower bound, as in the proof of \cite[Theorem~3.3]{tong2022rare},
the ball in (ii) lies in the rare event set, and every
point of the ball has norm at most $\eta+2R$, so
$P\geq c_R\exp(-\tfrac12(\eta+2R)^2)$, where $c_R>0$ is the volume of the ball
times $(2\pi)^{-n_\theta/2}$.

The point $\theta_j^\star$ lies in the rare event set, and $F_j(U,\cdot)$ is
bounded on every bounded set, so $\eta\to\infty$ as $z_j\to\infty$. The two
bounds give
\begin{equation*}
\begin{aligned}
  -\tfrac12(\eta+2R)^2+\log c_R&\leq\log P\leq\log\widehat P_{k_j}(U,\theta_j^\star)\\
  &\leq-\tfrac12\eta^2-\log\big(\sqrt{2\pi}\,\eta\big)+\tfrac{n_\theta-1}{2}\log\tfrac1\delta,
\end{aligned}
\end{equation*}
with $\delta$ replaced by $1$ when $k_j=1$. Both outer bounds are
$-\tfrac12\eta^2(1+o(1))$, which gives \eqref{eq:asymptotic_reformulation}.
\end{proof}

\begin{proof}[Proof of \cref{cor:asymptotic}]
By condition (i) of \cref{cor:log_asymptotics} and \cref{thm:single_level}(b),
at every feasible point of \LDTJ{} or \LDTI{}, each $\theta_j^\star$ is the LDT
optimizer $\theta_j^\star(U,z_j)$, and $(U,\omega)$ is feasible for the bilevel
optimization problem \eqref{eq:bilevel_split}, with the weights fixed at
$\omega_j=\alpha_j/\alpha$ for \LDTI{}. The probability constraints of
\eqref{eq:bilevel_split} are those of \eqref{eq:split_cc} and
\eqref{eq:general_cc_individual} with each probability replaced by its LDT
approximation, and, by \cref{cor:log_asymptotics}, the two agree on the
logarithmic scale as $z_j\to\infty$.
\end{proof}

\setcounter{table}{0}
\renewcommand{\theHtable}{B.\arabic{table}}
\section{Parameters of the numerical experiments}
\label{app:parameters}

\Cref{tab:parameters} lists the parameters used in both settings of
\cref{sec:numerical_experiments}. In both settings, the initial state is
uniform, with the total density equal to the nominal inflow density
$\bar\rho_{\mathrm m}$, split between AVs and HVs by $\beta$, and with the HVs at
the equilibrium speed.
For the metering rate $r$, ALINEA predicts the
ramp queue at the next time step as
$\hat Q_k(r)=Q(t_k)+\Delta t\,\big(d(t_k;\theta^{\ramp})-r\,m(t_k)\big)$, where
$m(t_k)=\min\{q_{\ramp}^{\max},\,d(t_k;\theta^{\ramp})+Q(t_k)/\Delta t\}$ is the
flow admitted for $r=1$ in \eqref{eq:ramp_discharge}. The queue override in
\eqref{eq:alinea} is
\begin{equation}
  r_Q(t_k)=
  \begin{cases}
    0, & \hat Q_k(0)\leq z_Q,\\[2pt]
    1, & \hat Q_k(1)\geq z_Q,\\[2pt]
    \dfrac{\hat Q_k(0)-z_Q}{\Delta t\,m(t_k)}, & \text{otherwise}.
  \end{cases}
  \label{eq:alinea_queue}
\end{equation}
The number $N_{\mathrm{risk}}$ of samples of the CVaR term scales with $1/\alpha$,
and $N_{\mathrm{risk}}\alpha=10$ samples lie in the worst $\alpha$ fraction for
both risk thresholds. For $\alpha=5\%$, Scenario-MinMax uses the nominal scenario
$\theta=0$ and $7121$ random scenarios, following \cite{campi2008exact}, although
\eqref{eq:minmax_num} is nonconvex.

\begin{table}[!ht]
\centering
\caption{Parameters used in both settings}
\label{tab:parameters}
\footnotesize
\setlength{\tabcolsep}{4pt}
\renewcommand{\arraystretch}{1.0}
\begin{tabularx}{\linewidth}{@{}L{0.15\linewidth}YL{0.31\linewidth}@{}}
\toprule
Notation & Meaning & Value \\
\midrule
\multicolumn{3}{@{}l}{\emph{Traffic model}} \\
$L$, $T$ & road length, time horizon & $1$, $5$ \\
$u_{\mathrm f}$, $\rho_{\mathrm{jam}}$ & free-flow speed, jam density & $1$, $1$ \\
$\gamma$ & exponent of the hesitation function $h(\rho)=\rho^{\gamma}$ & $1$ \\
$\tau$ & relaxation time & $0.5$ \\
$q_{\ramp}^{\max}$ & ramp capacity & $0.0872$ \\
$x_{\ramp}$, $\sigma_{\mathrm g}$ & center and width of the merge profile $g_{\ramp}$ & $0.3$, $0.03$ \\
$\mathcal D_{\mathrm m}$ & merge region $[x_{\ramp}-4\sigma_{\mathrm g},\,x_{\ramp}+4\sigma_{\mathrm g}]$ & $[0.18,0.42]$ \\
$\zeta$ & weight of the rejected ramp demand in \eqref{eq:objective} & $7.567$ \\
\addlinespace[2pt]
\multicolumn{3}{@{}l}{\emph{Uncertain inputs}} \\
$\bar d$, $\bar\rho_{\mathrm m}$ & nominal on ramp demand and upstream mainline inflow density (constant) & $0.0727$, $0.3$ \\
$n_{\ramp}$, $n_{\mathrm m}$ & truncation orders in \eqref{eq:temporal_kl} & $10$, $10$ ($n_\theta=20$) \\
$\sigma_{\ramp}$, $\ell_{\ramp}$ & standard deviation and correlation length in $C_{\ramp}$ & $0.22$, $0.26$ \\
$\sigma_{\mathrm m}$, $\ell_{\mathrm m}$ & standard deviation and correlation length in $C_{\mathrm m}$ & $0.20$, $0.26$ \\
$\varepsilon$ & parameter of the smooth positive-part map $s_\varepsilon$ & $0.01$ \\
\addlinespace[2pt]
\multicolumn{3}{@{}l}{\emph{Risks}} \\
$\mathcal S_\rho$, $\mathcal S_v$ & monitoring windows of the density and speed difference risks & $[0.35,0.6]\times[0,T]$ \\
$\mathcal S_Q$ & monitoring window of the queue risk & $[0,T]$ \\
$\ell_v$ & separation in the speed difference risk & $0.1$ \\
$z_\rho$, $z_Q$, $z_v$ & thresholds of the density, queue, and speed difference risks & $0.5651$, $0.1039$, $0.7112$ \\
\addlinespace[2pt]
\multicolumn{3}{@{}l}{\emph{Baselines}} \\
$K_R$, $r_{\min}$ & gain and lower bound in \eqref{eq:alinea} & $8$, $0.05$ \\
$\hat\rho$ & set point in \eqref{eq:alinea} & $0.5$ (Setting~1), $0.45$ (Setting~2) \\
$c_\rho$, $c_Q$, $c_v$ & weights in \eqref{eq:joint_excess} & $1$, $13.76$, $1$ \\
$W_{\mathrm{CVaR}}$, $W_G$ & weights in \eqref{eq:cvar_num} and \eqref{eq:minmax_num} & $500$, $500$ \\
$N_{\mathrm{risk}}$ & samples of the CVaR term & $5000$ ($\alpha=0.2\%$), $2000$ ($\alpha=0.5\%$) \\
$N_{\mathrm s}$ & scenarios of Scenario-MinMax ($\alpha=5\%$) & $7122$ \\
\bottomrule
\end{tabularx}
\end{table}
\FloatBarrier

\section*{Declaration of generative AI and AI-assisted technologies in the manuscript preparation process}
During the preparation of this work the authors used Claude (Anthropic) to revise the wording and organization of the text and to edit the LaTeX source. After using this tool, the authors reviewed and edited the content as needed and take full responsibility for the content of the published article.

\bibliographystyle{elsarticle-num}
\bibliography{reference/conference_refs,reference/ress_traffic_risk_refs,reference/traffic_control_refs}

\end{document}